\PassOptionsToPackage{numbers,sort&compress}{natbib}
\documentclass[11pt,a4paper]{article}
\usepackage[margin=21mm]{geometry}
\usepackage[T1]{fontenc}
\usepackage{lmodern}
\usepackage{amsmath,amssymb,amsthm,mathtools}
\usepackage{bm}
\usepackage{graphicx}
\usepackage{booktabs}
\usepackage[numbers,sort&compress]{natbib}
\usepackage{setspace}
\usepackage[nopatch=footnote]{microtype}
\usepackage{xurl}
\usepackage[hidelinks]{hyperref}
\hypersetup{pdftitle={Spectral moment constraints and optimal bounds on correlation times},pdfauthor={Hankyul Koh and Wonho Jhe}}
\newtheorem{theorem}{Theorem}
\newtheorem{proposition}[theorem]{Proposition}
\newtheorem{corollary}[theorem]{Corollary}
\newtheorem{lemma}[theorem]{Lemma}
\newtheorem{appendixprop}[theorem]{Proposition}
\DeclareMathOperator{\sinc}{sinc}
\DeclareMathOperator{\dist}{dist}
\DeclareMathOperator{\supp}{supp}
\newcommand{\A}{\mathcal A}
\newcommand{\R}{\mathbb R}
\newcommand{\E}{\mathbb E}
\newcommand{\dd}{\,\mathrm d}

\begin{document}

\title{Spectral moment constraints and optimal bounds\\on correlation times}
\author{Hankyul Koh and Wonho Jhe\\[4pt]
\small Department of Physics and Astronomy, Seoul National University,\\
\small Seoul 08826, Republic of Korea\\
\small Multiscale Instruments Inc., Seoul 08510, Republic of Korea\\
\small physics113@snu.ac.kr, whjhe@snu.ac.kr}
\date{}
\maketitle

\begin{abstract}
The Green--Kubo formula relates shear viscosity to the time integral of an equilibrium stress correlation. How small can this integral be if the correlation remains nonnegative and one or two spectral moments are known? For continuous, even, integrable positive-definite functions $f\ge0$ with $f(0)=1$, we study the integral correlation time $J=\int_0^\infty f(t)\,dt$. Let $\Omega_1$ and $\Omega_2$ denote the mean absolute and root-mean-square angular frequencies. Using Fourier inequalities and certified numerical bounds, we show that $J\Omega_1$ and $J\Omega_2$ attain their separate minima but no sequence approaches both simultaneously. We characterize the range of $J\Omega_1$ at fixed $v=(\Omega_2/\Omega_1)^2$. The smallest possible ratio, $v=3/2$, forces a triangular spectrum up to dilation. As $v$ increases from this threshold, the infimum decreases from $\pi/3$ by an amount of order $(v-3/2)^{1/3}$. For fixed $v>3/2$ and $\Omega_1=1$, prescribing a positive integrable power-law asymptote leaves the infimum unchanged and prevents attainment. Imposing the corresponding lower bound from a specified late time raises the infimum by the area under that bound to leading order. Normalizing $f$ as a probability density leads to Laue's variance product, for which we prove $0.84422892102<\Lambda<0.84495025205$.
\end{abstract}

\section{Introduction}
\label{sec:intro}
The curvature of an equilibrium stress correlation at the origin sets a microscopic time scale when the second spectral moment is finite and nonzero. The Green--Kubo formula for shear viscosity \cite{Green1954,Kubo1957} involves a different time scale, the integral of the normalized correlation. If the correlation changes sign, cancellation can make this integral vanish at fixed curvature. If it remains nonnegative, how small can the integral be? Does the same spectrum minimize it when the mean absolute frequency replaces the root-mean-square frequency?

In classical extremal problems for positive-definite functions, one often prescribes a support or a sign region \cite{BoasKac1945,KolountzakisReveszTuran2003}. Here the spectrum is free to extend to arbitrarily high frequencies. The issue is whether the two moment constraints together give a stronger bound than either gives separately.

Let $\mathcal A$ consist of the continuous, even, positive-definite functions $f\in L^1(\mathbb R)$ with $f(0)=1$ and $f\ge0$. By Bochner's theorem and Fourier inversion \cite{Rudin1962}, each such $f$ has a continuous even probability density $q$ with
\begin{equation}
 f(t)=\int_{\mathbb R} e^{itu}q(u)\,du,\qquad
 J[f]=\int_0^\infty f(t)\,dt=\pi q(0),\qquad
 m_p=\int_{\mathbb R}|u|^p q(u)\,du .
 \label{eq:jpa_intro_spectral}
\end{equation}
For $p=1,2$ put $\Omega_p=m_p^{1/p}$. Under the dilation $f(t)\mapsto f(at)$, $a>0$, the frequency $\Omega_p$ is multiplied by $a$ and $J$ is divided by $a$. Thus the sharp coefficient in $J\ge C_p/\Omega_p$ is
\begin{equation}
 C_p=\inf_{f\in\mathcal A,\ 0<m_p<\infty} J[f]\Omega_p
    =\inf_{f\in\mathcal A,\ m_p=1} J[f].
 \label{eq:cp-definition}
\end{equation}
The first problem allows spectra of infinite variance. All pointwise statements about spectral densities use the continuous representative given by Fourier inversion.

\begin{theorem}[Optimal integral-time bounds]\label{thm:individual}
Both infima in \eqref{eq:cp-definition} are attained. Their values satisfy
\begin{align}
 0.968912329 &< C_1 < 0.968918055, \label{eq:jpa_intro_Cstar1}\\
 1.192145520 &< C_2 < 1.192147776. \label{eq:jpa_intro_Cstar}
\end{align}
\end{theorem}

\subsection{Simultaneous minimization}
For a given pair of frequencies, the separate estimates imply
\begin{equation}
 J\ge\max\{C_1/\Omega_1,C_2/\Omega_2\}.
 \label{eq:separate-bounds}
\end{equation}
The size of a coefficient alone does not determine which estimate is stronger. The bounds agree at $\rho=\Omega_2/\Omega_1=C_2/C_1$. The two enclosures in Theorem~\ref{thm:individual} alone give no information about whether a single profile can saturate both. To answer this question, set $X=Jm_1$ and $Y=J\sqrt{m_2}$. The point $(C_1,C_2)$ is the corner allowed by the separate estimates. A single inequality involving both moments excludes a neighbourhood of this corner. In particular, the two minimizing sets remain disjoint after any change of time scale.

We quantify the separation by minimizing $\max\{X/C_1,Y/C_2\}$. The infimum $\Gamma$ is attained and $1.00013355<\Gamma<1.00014122$. At a minimizer the two ratios are equal. Thus at the crossing the optimal joint bound is exactly $\Gamma$ times the common individual bound. Section~\ref{sec:joint} proves these assertions. Figure~\ref{fig:separation} shows the excluded region, and Fig.~\ref{fig:gain} gives the corresponding gain in the lower bound for $J$.

\subsection{What two prescribed moments determine}
There are two distinct reasons to use both moments. First, their ratio tests the sign assumption itself. Write $v=(\Omega_2/\Omega_1)^2$. If $v<3/2$, the correlation must become negative somewhere. At equality, nonnegativity fixes the entire spectrum up to scale. Second, for $v\ge3/2$ the ratio controls the sharp lower bound $V(v)$ on $J\Omega_1$. At the triangular endpoint the gain over the stronger separate estimate is about $7.58\%$. Near this endpoint the decrease in $V$ has the sharp exponent $1/3$. Farther along the boundary, $V$ becomes constant and eventually ceases to be attained. If additional information is available at long times, the onset of the tail matters. We compare a prescribed asymptotic coefficient with a pointwise lower bound beyond a given time in Section~\ref{sec:tailmain}. These features concern the full class of correlations. Whether a particular stress observable realizes a given profile is a separate question.

\subsection{From spectral width to a Fourier uncertainty problem}
The identity $J=\pi q(0)$ gives the single-moment problems a second interpretation. They minimize the central height of a spectrum of prescribed width. Since $f\ge0$, the normalized function $\widetilde q=f/(2J)$ is itself a probability density. Its characteristic function is $q/q(0)$, so the same moment bounds apply again, with the roles of time and frequency exchanged. The product of the two second-moment inequalities gives
\[
 \operatorname{Var}(q)\operatorname{Var}(\widetilde q)
 \ge 4C_2^4/\pi^2 .
\]
The infimum of the left side is Laue's constant \cite{Dreier1996,DreierEhmGneitingRichards2001}. Dreier et al.~\cite{DreierEhmGneitingRichards2001} proved $0.543<\Lambda<0.85024$. The correlation-time bound alone raises the lower endpoint to $0.81861053$. Exploiting the Fourier relation between the two densities further narrows the interval to $0.84422892102<\Lambda<0.84495025205$ (Theorem~\ref{thm:newlaue}, Appendix~\ref{app:laue}).

\subsection{Related extremal problems}
Pointwise positivity of a function and its Fourier transform is also central to Tur\'an and Delsarte problems \cite{BoasKac1945,KolountzakisReveszTuran2003,KolountzakisReveszPointwise2006,KolountzakisLevMatolcsi2025}. Those problems prescribe a support or a region on which the function has a specified sign. Existence and duality depend on the admissible class and the underlying group \cite{Ramabulana2025,BerdyshevaRamabulanaRevesz2026,BrouckeRevesz2026}. Related work concerns integral comparisons and extremal rays of the cone of doubly positive functions \cite{GaalRevesz2022,JamingMatolcsiRevesz2009}.

For a spectrum given by the law of $Z-Z'$ with $Z,Z'$ independent and identically distributed, the Gini mean difference inequality \cite{Binh2011} gives $m_1\le 2\sqrt{\operatorname{Var}Z/3}$. Since $m_2=2\operatorname{Var}Z$, this already implies $v\ge3/2$ when $0<\operatorname{Var}Z<\infty$. The difference representation does not cover all of $\mathcal A$. We prove rigidity at the threshold on the full class and show that restricting to such differences raises the infimum at every interior ratio (Theorem~\ref{thm:diff}). For the adjoint problem, finite Hermite trials already appear in \cite{Dreier1996}. Appendix~\ref{app:positive-density} proves density of the nonnegative finite Hermite cones in a weighted norm that controls the second moment.

Section~\ref{sec:bounds} explains how the sign condition enters linear response. Section~\ref{sec:joint} establishes the individual bounds and separates the minimizers. Section~\ref{sec:range} determines the attainable range at fixed moments and identifies two intervals of strict improvement. Section~\ref{sec:adjoint} applies the second-moment bound to Laue's problem. Appendices A--G give the supporting proofs and numerical certificates. Appendix~\ref{app:attain} proves the range and attainment results. The moment certificates are in Appendix~\ref{sec:residual}. Appendices~\ref{sec:dual} and \ref{app:end} give the measure and stability arguments used in Section~\ref{sec:range}. Appendix~\ref{app:laue} proves the sharper variance bounds. Appendices~\ref{app:structure} and~\ref{app:positive-density} establish the structural and approximation results for this problem.

\section{Spectral moments and the sign of a stress correlation}
\label{sec:bounds}
A finite second moment determines the initial curvature of a correlation. The integral time depends on the entire decay. We first identify the two moments for an equilibrium stress and then show why a sign condition is needed to bound its integral.

\subsection{Stress correlations and their spectral measures}
Let $\sigma$ denote the centered shear flux and $C_\sigma$ its equilibrium correlation. The Green--Kubo relation \cite{Green1954,Kubo1957,EvansMorriss2008} reads
\begin{equation}
 \eta=G_K\tau_K,\qquad \tau_K=J[F],\qquad F(t)=C_\sigma(t)/C_\sigma(0),
 \label{eq:gk-normalization}
\end{equation}
where $G_K>0$ is the equal-time prefactor. For example, if $\sigma$ is the volume-averaged shear stress in volume $\mathcal U$, the finite-volume prefactor is $\beta_T\mathcal U C_\sigma(0)$, with $\beta_T=(k_{\mathrm B}T)^{-1}$ and $C_\sigma$ the canonical Kubo correlation (the ordinary covariance in the classical case). We take the thermodynamic limit before the infinite-time integral. We assume a finite limiting prefactor and a continuous, integrable limiting correlation when using the formula for $\eta$. For a Hermitian flux with finite, nonzero Kubo norm, the Kubo correlation is real, even and positive definite. The same holds for a real classical stationary flux with a continuous autocorrelation. In either case
\begin{equation}
 F(t)=\int_0^\infty\cos(\omega t)\,\mathrm{d}\mu(\omega),
 \qquad \int_0^\infty\mathrm{d}\mu=1,
 \label{eq:spectral}
\end{equation}
where $\mu$ is a nonnegative measure. In a finite-volume energy eigenbasis, with inverse temperature $\beta_T=(k_{\mathrm B}T)^{-1}$ and probabilities $p_a=e^{-\beta_T E_a}/Z$, the Kubo correlation is a sum of terms
\begin{align}
 C_\sigma(t)&=\sum_{a,b}w_{ab}|\sigma_{ab}|^2 e^{i(E_a-E_b)t/\hbar},\\
 w_{ab}&=\frac{p_a-p_b}{\beta_T(E_b-E_a)}.
\end{align}
For equal energies the weight is its continuous limit $p_a$. The weights are nonnegative and symmetric. In the thermodynamic limit, when $\mu$ has a density and the relevant Fourier inversion exists, the dissipative spectrum is $\eta(\omega)=(\pi/2)G_K q_+(\omega)$ for $\omega>0$ and by continuity at zero. Here $q_+$ denotes the half-line spectral density. In the full-line convention $q(u)=q_+(|u|)/2$. Thus the normalized spectrum has unit integral and units of time. When the second moment exists, define
\begin{equation}
 \Omega_2^2=-F''(0)=\int_0^\infty\omega^2\,\mathrm{d}\mu(\omega).
 \label{eq:omegaJ}
\end{equation}
In the domain of the generator of time translations in the Kubo inner product, write $\dot\sigma=(i/\hbar)[\hat H,\hat\sigma]$. The spectral theorem and stationarity then give
\begin{equation}
 \Omega_2^2=\frac{(\dot\sigma,\dot\sigma)_K}{(\sigma,\sigma)_K}.
 \label{eq:commutatorfreq}
\end{equation}
The root-mean-square angular frequency $\Omega_2$ determines the initial curvature of the stress correlation,
\begin{equation}
 F(t)=1-\frac{\Omega_2^2t^2}{2}+o(t^2).
\end{equation}
The time scale $1/\Omega_2$ need not coincide with the integrated relaxation time. When the first moment exists, define
\begin{equation}
 \Omega_1=\int_0^\infty\omega\,\mathrm{d}\mu(\omega).
 \label{eq:omega1}
\end{equation}
Thus $\Omega_1=m_1$ and $\Omega_2=\sqrt{m_2}$ in the full-line notation of Section~\ref{sec:intro}. Evenness gives $F'(0)=0$ whenever the derivative exists. Cauchy--Schwarz gives $\Omega_1\leq\Omega_2$, and $\Omega_1$ may remain finite when $\Omega_2$ diverges. Both scales are defined independently of the zero-frequency viscosity. Unless stated otherwise, second-moment estimates assume $0<\Omega_2<\infty$. The bound involving $\Omega_1$ requires only a finite first absolute moment. In singular models even the spectral normalization can fail. For example, an unregularized positive shear spectrum with an $\omega^{-1/2}$ tail \cite{TaylorRanderia2010} has infinite total weight. Such a spectrum lies outside the present hypotheses.

\subsection{Fixed curvature and vanishing integral time}
The spectrum in Eq.~\eqref{eq:spectral} is nonnegative, but the correlation can change sign. This distinction matters even if the initial curvature is known exactly.

\begin{proposition}\label{prop:moment_counterexample}
For every $\Omega_0>0$ there is a family of normalized, real, even, positive-definite, integrable functions with $-F''(0)=\Omega_0^2$ and $\int_0^\infty F(t)\,\mathrm dt\to0$.
\end{proposition}
\begin{proof}
Fix $\Omega_0>0$ and consider the family
\begin{align}
 F_\delta(t)&=e^{-\delta^2t^2/2}\cos(\omega_\delta t),\\
 \omega_\delta&=\sqrt{\Omega_0^2-\delta^2},
 \qquad 0<\delta<\Omega_0.
\end{align}
Its full even spectral density is the equally weighted sum of two Gaussian densities centered at $\pm\omega_\delta$ with variance $\delta^2$. It is normalized and nonnegative. Every member satisfies $F_\delta(0)=1$ and $-F_\delta''(0)=\Omega_0^2$. Nevertheless,
\begin{equation}
 \tau_\delta=\sqrt{\frac{\pi}{2}}\frac{1}{\delta}
 \exp\left(-\frac{\Omega_0^2-\delta^2}{2\delta^2}\right)
 \longrightarrow0
 \label{eq:counterexample}
\end{equation}
as $\delta\to0^+$.
\end{proof}
The spectral peaks remain away from the origin while their widths tend to zero. Consequently the spectral density at zero can vanish in the limit even though the initial curvature is fixed. This example concerns the class of abstract correlations. Realization by a fluid Hamiltonian would require additional microscopic information.

\subsection{A short-time cosine envelope}
Although $\Omega_2$ alone gives no positive lower bound on the integral time, it controls the initial positive contribution. The following form of the classical cosine bound suffices here. Matysiak and Szab{\l}owski \cite[Theorem~1]{MatysiakSzablowski2001} attribute the stronger comparison up to $\Omega_2|t|=\pi$ to Ro{\ss}berg. We include a short proof on the interval used below.
\begin{proposition}[Cosine envelope]\label{prop:cosine_envelope}
Let $F$ be continuous, real, even and positive definite with $F(0)=1$ and second spectral moment $0<\Omega_2^2<\infty$. Then $F(t)\geq\cos(\Omega_2t)$ for $0\leq t\leq\pi/(2\Omega_2)$.
\end{proposition}
\begin{proof}
The function $D_0(s)=\cos(\min\{\sqrt s,\pi\})$ is a convex nonincreasing minorant of $\cos\sqrt s$ on $s\ge0$. For $0<r<\pi$, $4r^3D_0''(r^2)=\sin r-r\cos r$ is nonnegative since its derivative is $r\sin r$. At $s=\pi^2$ the left derivative vanishes. Jensen's inequality gives, for $0\le\Omega_2 t\le\pi/2$,
\begin{equation}
 F(t)\ge\int_0^\infty D_0(\omega^2t^2)\dd\mu(\omega)
 \ge D_0(\Omega_2^2t^2)=\cos(\Omega_2t).
 \label{eq:cosine_time}
\end{equation}
\end{proof}
The estimate is sharp for a spectral point mass at $\Omega_2$. Such a correlation does not decay. The sharp constant for the integrated bound therefore requires a separate argument. This short-time estimate is related to the Mandelstam--Tamm bound for operator evolution \cite{Carabba2022}. If $\Omega_2=0$, the spectral measure is concentrated at zero and $F\equiv1$.

Assume now that $F(t)\geq0$ for all $t\geq0$ and $F$ is integrable. The positive contribution up to the first zero of the envelope gives
\begin{align}
 \tau_K&\geq\int_0^{\pi/(2\Omega_2)}\cos(\Omega_2t)\,\mathrm{d}t
 =\frac1{\Omega_2},\\
 \eta&\geq\frac{G_K}{\Omega_2}.
 \label{eq:boundtime}
\end{align}
For $F\in\mathcal A$, the definition of $C_2$ improves this to $\eta\ge G_K C_2/\Omega_2$. The elementary estimate also applies to the positive part of a sign-changing correlation.

Let $F_\pm=\max\{0,\pm F\}$ and $A_-=\int_0^\infty F_-(t)\,\mathrm{d}t$. For integrable $F$, Eq.~\eqref{eq:cosine_time} implies $\int F_+\,\mathrm{d}t\geq1/\Omega_2$. Subtracting the negative contribution and using passivity yields
\begin{equation}
 \eta\geq\frac{G_K}{\Omega_2}\max\{0,1-\Omega_2 A_-\}.
 \label{eq:negative_time_bound}
\end{equation}
The bound is positive when $\Omega_2 A_-<1$. Equilibrium and spectral positivity alone impose no such condition. If the right-hand side vanishes, the estimate leaves the viscosity undetermined.

\section{Individual moment bounds and separation of the minimizers}
\label{sec:joint}
For $f\in\mathcal A$ write $J=J[f]$ and let $\mu$ be the law of $|U|$ when $U$ has density $q$. Thus $f(t)=\int_0^\infty \cos(tu)\,d\mu(u)$. At a fixed ratio $\rho=\sqrt{m_2}/m_1$ the point $(X,Y)$ lies on the ray $Y=\rho X$. The inequalities $X\ge C_1$ and $Y\ge C_2$ restrict its coordinates separately. To decide whether the corner $(C_1,C_2)$ can be approached, we need an inequality involving both moments of the same measure.

\subsection{The two individual extremal problems}
\label{sec:individual}
\begin{proof}[Proof of Theorem~\ref{thm:individual}]
\emph{Attainment.}
Dilation to $m_p=1$ turns $Jm_p^{1/p}$ into $J$. Lemma~\ref{lem:individual} proves compactness at this normalization. The key point is that loss of either area or moment in a weak limit would give a product strictly below the infimum.

\emph{Lower and upper bounds.}
For a half-line spectral probability $\mu$ of unit $p$th moment, a pointwise minorant
\[
 \frac{\sin(Tu)}u+b u^p\ge c+\sum_j a_j\cos(t_j u),
 \qquad a_j,b\ge0,
\]
implies $J\ge c-b$ on integration. Indeed, the sine kernel integrates to $\int_0^T f$, the cosine terms give $a_j f(t_j)\ge0$ and the omitted time tail is nonnegative. Appendix~\ref{sec:dual} shows that the supremum of these finite bounds is $C_p$. For efficient lower bounds, we also retain a weighted part of the tail as in Proposition~\ref{prop:mixed}. Appendix~\ref{sec:residual} certifies the pointwise inequalities, then integrates their residuals against lower bounds for the minimizing densities. This proves the left sides of \eqref{eq:jpa_intro_Cstar1} and \eqref{eq:jpa_intro_Cstar}. The admissible spline trials in Appendix~\ref{sec:spline-primal} give the right sides.
\end{proof}

\paragraph{Construction and verification of the bounds.}
The upper bounds use translated cubic splines for the moment problems (Appendix~\ref{sec:spline-primal}) and a Fourier-invariant Hermite expansion for the variance product (Appendix~\ref{app:laue}). We used ChatGPT (OpenAI) to explore proof strategies, suggest trial functions and assist in writing and testing the verification programs. Linear programming supplied candidate coefficients. For a lower bound, the tests cover the intervals between nodes and the unbounded tail. For an upper bound, they establish admissibility of the trial function. The rational input lists were compared with the coefficients read by the programs. A second implementation checked the Fourier interpolation inequality using 34 nodes in place of 32. The tests in Appendices~\ref{sec:residual} and \ref{app:laue} establish the bounds in Theorems~\ref{thm:individual}, \ref{thm:balance} and \ref{thm:newlaue} for the specified inputs without assuming optimality of the numerical search.

\paragraph{What the two minimizers must satisfy.}
Let $f_p$ minimize $J$ at $m_p=1$, with spectral density $q_p$. Varying each profile by a pair of time translates gives $m_2<2$ and $m_3\le2m_2$ for $f_1$, and $m_4\le3$ for $f_2$ (Lemma~\ref{lem:individual}). In particular the first problem needs no variance assumption to give a finite variance at its minimum.

The two problems impose different lower bounds on the central part of the spectrum. Multiply $f_p(t)$ by $(1+\cos rt)/2$. The resulting integral is $C_p[1+q_p(r)/q_p(0)]/2$. The new first moment for $p=1$ is $1+\Delta(r)/2$, where $\Delta(r)=2\int_0^{|r|}(|r|-u)q_1(u)\,du$, and the new second moment for $p=2$ is $1+r^2/2$. Minimality yields the modulation inequalities
\begin{equation}
 \frac{q_1(r)}{q_1(0)}\ge\frac{4}{2+\Delta(r)}-1,
 \qquad
 \frac{q_2(r)}{q_2(0)}\ge\frac{2}{\sqrt{1+r^2/2}}-1 .
 \label{eq:modulation}
\end{equation}
These estimates explain why the residual in a dual inequality cannot be discarded without loss. In particular, $q_2$ is positive on $|r|<\sqrt6$. Appendix~\ref{sec:arith} sharpens the first estimate and shows that $q_1$ is positive on $[-2.73,2.73]$.

\subsection{A time weight for the first absolute moment}
To bound both products at once, we retain part of the integral beyond a time $T$ and express it in terms of the first moment. Let $T>0$, $b,d\geq0$ and $2b\leq\pi T^2$. Define
\begin{equation}
 K_T(u)=\frac{\sin(Tu)}u,\qquad
 H_T(u)=\frac{2}{\pi T}\big[\cos(Tu)+Tu\,\operatorname{Si}(Tu)\big],
 \qquad \operatorname{Si}(z)=\int_0^z\frac{\sin y}{y}\,dy ,
 \label{eq:certificate-kernels}
\end{equation}
using continuous values at zero. Both kernels extend to even entire functions. For positive $x_j$ and nonnegative $a_j$ set
\begin{equation}
 R(u)=K_T(u)+bH_T(u)+du^2-c-\sum_j a_j\cos(x_j u).
 \label{eq:mixed_residual}
\end{equation}
\begin{proposition}[Two-moment certificate]\label{prop:mixed}
When $R\geq0$ on $[0,\infty)$, one has
\begin{equation}
 J+bm_1+dm_2-c
 =\int R\,d\mu+\sum_j a_j f(x_j)
    +\int_T^\infty\left(1-\frac{2b}{\pi t^2}\right)f(t)\,dt
 \geq0 .
 \label{eq:mixed_identity}
\end{equation}
Only moments with positive coefficients need to be finite.
\end{proposition}
\begin{proof}
The first absolute moment formula \cite{Brown1972} uses $\int_0^\infty(1-\cos(tu))t^{-2}\,dt=\pi |u|/2$. Indeed, inserting $t^{-2}=\int_0^\infty s e^{-st}\,ds$ and using Tonelli reduces the integral to $\int_0^\infty u^2/(s^2+u^2)\,ds$. Integration by parts on the finite interval now gives
\[
 H_T(u)=\frac2\pi\left[\frac1T+\int_0^T
 \frac{1-\cos(tu)}{t^2}\,dt\right]
 =|u|+\frac2\pi\int_T^\infty\frac{\cos(tu)}{t^2}\,dt .
\]
Inserting this representation into the spectral integral of \eqref{eq:mixed_residual} proves \eqref{eq:mixed_identity} by Fubini.
\end{proof}
Keeping this explicit part of the time tail cancels the cusp of $|u|$ at zero in the residual. The remaining tail is nonnegative because $2b\leq\pi T^2$.

\paragraph{Pointwise tests.}
The first four rows use \eqref{eq:mixed_residual}. The last row adds $eu^3$ on the half-line, with $e=0.000046$ and $d<0$, to control the second moment of a first-moment minimizer. Adding $em_3$ on the left of \eqref{eq:mixed_identity} gives the same identity whenever $m_3<\infty$. Its proof uses no sign restriction on $d$. Appendix~\ref{sec:verify_joint} verifies the five residuals globally.
\begin{center}\small
\setlength{\tabcolsep}{4.6pt}
\begin{tabular}{rrrrrr}
\toprule
Row & $T$ & Nodes & $b$ & $d$ & $c$\\
\midrule
1 & 70 & 142 & 0.9684830018434569 & 0 & 1.9373951731180489\\
2 & 155 & 198 & 0 & 0.5961133590791545 & 1.7882588641425955\\
3 & 50 & 82 & 0.6961643030022061 & 0.0900000000000000 & 1.8014328239282250\\
4 & 83 & 134 & 0.5190095245213107 & 0.1490000000000000 & 1.7136220791498465\\
5 & 70 & 140 & 0.9700109535776652 & $-0.0006500000000000$ & 1.9380672204329337\\
\bottomrule
\end{tabular}
\end{center}
The first two rows imply $C_1>0.96891217$ and $C_2>1.19214549$ by setting the corresponding moment to one. These preliminary bounds enter the residual estimates below.

\paragraph{Upper certificates.}
We take $h(t)=\sinc^4(t/2)P(\cos t)$ with nonnegative Chebyshev coefficients of $P$. The spectrum is a nonnegative mixture of translated cubic splines, and $P\ge0$ on $[-1,1]$ gives $h\ge0$. We write $L_p,U_p$ for the endpoints in Theorem~\ref{thm:individual}.

\subsection{A uniform obstruction to simultaneous optimality}
\begin{theorem}[Separation under all dilations]\label{thm:separation}
For every admissible correlation with finite second moment, put $X=Jm_1$ and $Y=J\sqrt{m_2}$. Then
\begin{equation}
 \max\{X/C_1,Y/C_2\}>1.00013355 .
 \label{eq:joint_gap}
\end{equation}
In particular no dilation of any minimizer of one problem minimizes the other. Every first-moment minimizer at $m_1=1$ has $m_2>1.51500578$, and every second-moment minimizer at $m_2=1$ has $m_1>0.81295288$.
\end{theorem}
\begin{proof}
Take $b,d,c$ from the row with $T=83$. Replacing $f(t)$ by $f(Jt/s)$ sets its integral to $s>0$ and its moments to $X/s$ and $Y^2/s^2$. Proposition~\ref{prop:mixed} therefore gives
\begin{equation}
 s+bX/s+dY^2/s^2\geq c\qquad(s>0).
 \label{eq:joint_curve}
\end{equation}
For $s=0.96949$ and $g=1.00013355$, exact rational comparison gives
\[
 c-s-bgU_1/s-d(gU_2/s)^2>1.59\times10^{-8}.
\]
Hence $X\le gU_1$ and $Y\le gU_2$ are incompatible. Appendix~\ref{sec:arith} retains the integrated residuals of rows 3 and 4 to give the stated cross-moment bounds.
\end{proof}

Theorem~\ref{thm:separation} rules out simultaneous minimization. We now minimize the larger of the two relative losses.

\begin{theorem}[Best simultaneous approximation]\label{thm:balance}
Over the class of Theorem~\ref{thm:separation}, define
\begin{equation}
 \Gamma=\inf_f\max\{X/C_1,Y/C_2\}.
 \label{eq:gamma-definition}
\end{equation}
This infimum is attained and satisfies
\begin{equation}
 1.00013355<\Gamma<1.00014122 .
 \label{eq:gamma_bounds}
\end{equation}
Every minimizer satisfies
\begin{equation}
 X/C_1=Y/C_2=\Gamma,\qquad
 \sqrt{m_2}/m_1=C_2/C_1.
 \label{eq:balanced-ratios}
\end{equation}
\end{theorem}
\begin{proof}
Normalize a minimizing sequence by dilation to $J=1$. Its second moments are bounded, so the spectral probabilities are tight. Along a weakly convergent subsequence the correlations converge pointwise to a normalized, nonnegative positive-definite limit. Fatou gives $0<J\le1$ for the limit, and lower semicontinuity of the two moments gives $m_1\le\Gamma C_1$ and $\sqrt{m_2}\le\Gamma C_2$. If $J<1$, both ratios would be below $\Gamma$. Thus $J=1$ and the limit minimizes. Applying Theorem~\ref{thm:separation} to this minimizer gives the strict lower bound in \eqref{eq:gamma_bounds}.

If just one ratio were maximal, mix the minimizer at $J=1$ with a small amount of a minimizer of that individual objective, also scaled to $J=1$. Existence was established at the start of this section. Lemma~\ref{lem:individual} ensures that a first-moment minimizer has finite second moment. Both constituents of the mixture therefore have finite second moments and the mixture still has $J=1$. The moments $m_1,m_2$ are affine under mixing, so the larger ratio strictly decreases because $\Gamma>1$, and the smaller remains below $\Gamma$ by continuity. This contradicts minimality.

The joint trial of degree 225 in Appendix~\ref{sec:spline-primal} satisfies $X<1.00014122 L_1$ and $Y<1.00014122 L_2$. This proves the upper bound on $\Gamma$.
\end{proof}

\begin{figure}[!htbp]
\centering
\includegraphics[width=\linewidth]{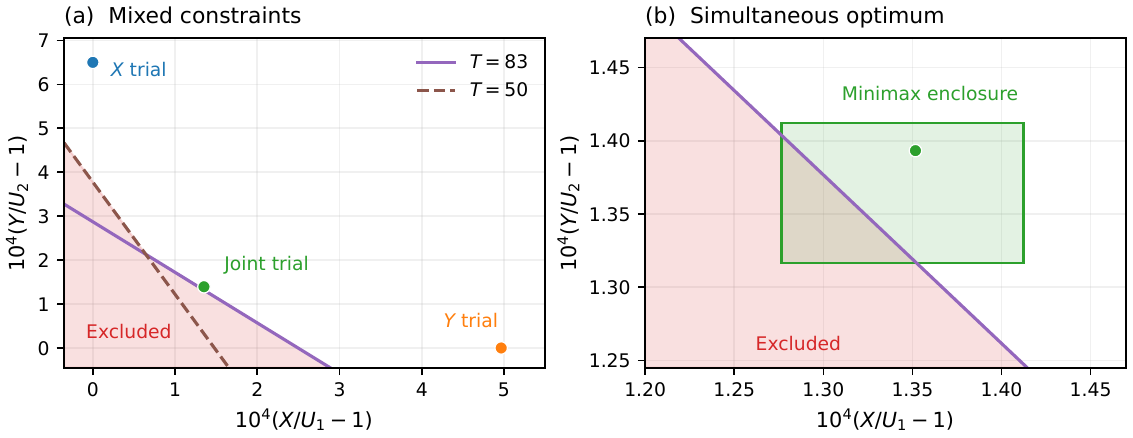}
\caption{\small \textbf{Feasible and excluded pairs of correlation products.} (a) The mixed tests in Eq.~\eqref{eq:joint_curve} exclude the red region, with $s=0.96891806$ for $T=50$ and $s=0.96949$ for $T=83$. The dots are admissible spline trials from Appendix~\ref{sec:spline-primal}. (b) The green rectangle encloses the coordinates of a minimax solution by $X=\Gamma C_1$ and $Y=\Gamma C_2$. Only the part outside the excluded region can be feasible. The dot shows the joint trial.}
\label{fig:separation}
\end{figure}

Figure~\ref{fig:separation} compares the excluded region with the spline trials and magnifies the minimax enclosure.

\subsection{Bounds from two measured frequencies}
For a normalized nonnegative Green--Kubo correlation with both moments finite, put $\rho=\Omega_2/\Omega_1$. For either mixed row $T=50,83$ apply its certificate to $f(at/m_1)$ for any $a>0$. The integral is $X/a$ and the moments are $a$ and $a^2\rho^2$. Hence, using the coefficients of that row,
\begin{equation}
 \frac{\eta\Omega_1}{G_K}
 \geq \max_{a>0}a(c-ba-d\rho^2a^2)
 =a_\rho^2(b+2d\rho^2a_\rho),\qquad
 a_\rho=\frac{c}{b+\sqrt{b^2+3cd\rho^2}} .
 \label{eq:joint_viscosity}
\end{equation}
The maximum follows by setting the derivative of the cubic to zero. Even $a=1$ gives $P_T(\rho)=c-b-d\rho^2$ with
\[
 \max\{P_{50}(\rho),P_{83}(\rho)\}>\max\{U_1,U_2/\rho\}
 \quad (1.23009\leq\rho\leq1.23085).
\]
Indeed $P_T$ decreases and $\rho P_T$ increases throughout this band since $c-b-3d(1.23085)^2>0$ for both rows. For $(T,l,h)$ equal to $(83,1.23009,1.23073)$ and $(50,1.23021,1.23085)$, rational comparison gives $P_T(h)>U_1$ and $lP_T(l)>U_2$. The intervals overlap. Thus the joint bound improves the maximum formed with the two exact, separately optimal constants throughout the band. For example, $P_{83}(1.2304)>0.9690438$. This is a conditional statement for a spectrum with that ratio. It makes no assertion about the existence of a fluid attaining it.

The band is nonempty even within the abstract admissible cone. For the triangular spectral density $(1-|u|)_+$ the ratio is $\sqrt{3/2}$, whereas for a Gaussian it is $\sqrt{\pi/2}$. Convex mixtures preserve both positivity constraints and vary the ratio continuously between the endpoint values.

\begin{figure}[!htbp]
\centering
\includegraphics[width=\linewidth]{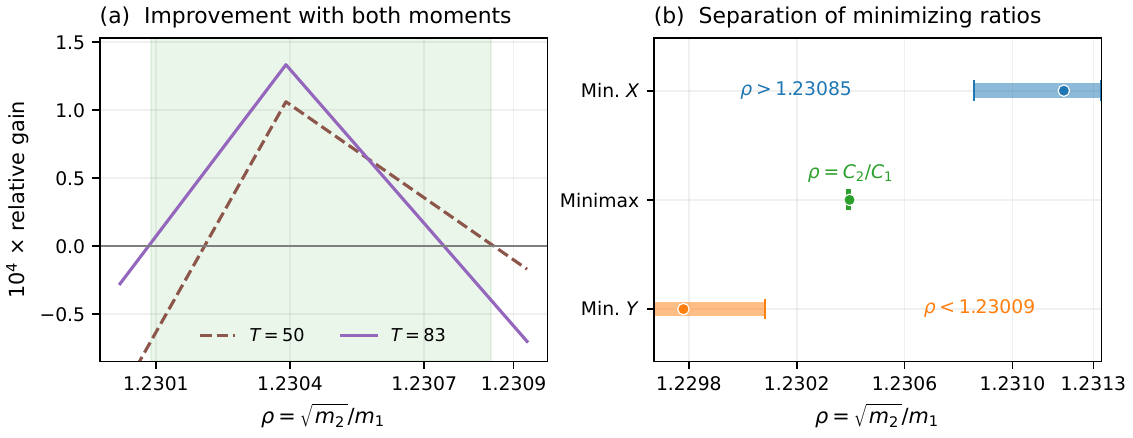}
\caption{\small \textbf{Joint viscosity bounds and frequency ratios of minimizers.} (a) Each optimized bound in Eq.~\eqref{eq:joint_viscosity} is divided by $\max\{U_1,U_2/\rho\}$ and reduced by one. The shaded band marks the interval of strict improvement proved in the text. (b) Bars show necessary ratio ranges clipped to the plotted window. Dots give the ratios of the three trials. The regions outside the excluded set carry no assertion of attainability.}
\label{fig:gain}
\end{figure}

\paragraph{Separation in the moment ratio.}
The same ratio $\rho=Y/X$ distinguishes the three optimization problems in Fig.~\ref{fig:gain}. At $m_1=1$, a minimizer of $X$ has $m_2>1.51500578$ by Appendix~\ref{sec:arith}. Hence $\rho>1.23085$. At $m_2=1$, a minimizer of $Y$ has $m_1>0.81295288$, so $\rho<1.23009$. By Theorem~\ref{thm:balance} the minimax ratio is exactly $C_2/C_1$, strictly between these ranges.

\section{The sharp integral bound at two prescribed moments}
\label{sec:range}
Figure~\ref{fig:gain} resolves the small gain where the separate estimates cross. A second mechanism operates near the smallest admissible ratio. There the two moments constrain the entire spectrum. We first determine which pairs of moments are possible, then ask where the separate estimates lose information.

\subsection{Attainable integral times}
\newcommand{\B}{\mathcal B} Let $\B$ denote the class obtained by dropping $f\ge0$ from $\A$. For $f\in\B$ we use Fourier inversion \cite{Rudin1962} in the form
\begin{equation}
 f(t)=\int_{\R}\cos(tu)q(u)\dd u,\qquad
 q(u)=\frac{1}{2\pi}\int_{\R}e^{-itu}f(t)\dd t,\qquad J=\pi q(0).
 \label{eq:fourier}
\end{equation}
On $\A$ we also have $q(u)\le q(0)$. Let $U$ have density $q$ and let $\mu$ be the law of $|U|$. Write $(x)_+=\max\{x,0\}$. Assume $m_2<\infty$ and set $v=\rho^2=m_2/m_1^2$. The products $X=Jm_1$ and $Y=\rho X$ are invariant under dilation, so we define
\begin{equation}
 V(v)=\inf\{J(f):f\in\A,\ m_1=1,\ m_2=v\}.
 \label{eq:V}
\end{equation}
For an admissible stress correlation the sharp bound is
\begin{equation}
 \eta\ \ge\ \frac{G_K}{\Omega_1}\,V\!\left(\frac{\Omega_2^2}{\Omega_1^2}\right).
 \label{eq:physical}
\end{equation}
Sharpness refers to this correlation class. Realizability by a specific Hamiltonian is a separate physical question.
\begin{theorem}[Two fixed spectral moments]\label{thm:range}
For prescribed $m_1>0$ and $0\le m_2<\infty$, Table~\ref{tab:range} gives the exact range of $X=m_1 J$. There are $3/2<v_-\le v_+<2$ such that $V$ is continuous on $[3/2,\infty)$, strictly decreasing and strictly convex on $[3/2,v_-]$, and equal to $C_1$ for $v\ge v_-$. We do not know whether $v_-=v_+$. At $v=3/2$ the unique solution in $\A$ satisfies
\begin{equation}
 f(t)=\sinc^2(3m_1t/2),\qquad
 \eta=\frac{\pi G_K}{3\Omega_1},
 \label{eq:physicaltri}
\end{equation}
where $\sinc x=\sin(x)/x$ and $\sinc 0=1$.
\end{theorem}

\begin{table}[htbp]
\centering
\caption{Exact range of the dimensionless integral $X$ at fixed $m_1,m_2$. Square brackets denote attainable endpoints.}
\label{tab:range}
\renewcommand{\arraystretch}{1.16}
\small\begin{tabular*}{\linewidth}{@{\extracolsep{\fill}}lll@{}}
\toprule
Squared ratio $v$ & Unrestricted time sign ($\B$) & Nonnegative in time ($\A$)\\
\midrule
$v\le1$ & $\varnothing$ & $\varnothing$\\
$1<v<3/2$ & $[0,\infty)$ & $\varnothing$\\
$v=3/2$ & $[0,\infty)$ & $\{\pi/3\}$\\
$3/2<v\le v_+$ & $[0,\infty)$ & $[V(v),\infty)$\\
$v>v_+$ & $[0,\infty)$ & $(C_1,\infty)$\\
\bottomrule
\end{tabular*}
\end{table}

At $v_-$ the second moment stops raising the optimal lower bound. The last ratio at which the bound is attained is $v_+$. Appendix~\ref{sec:arith} gives $1.51500578<v_-\le v_+<1.543769$. Appendix~\ref{sec:free} constructs the unrestricted spectra. We prove the threshold and endpoint law below. Appendix~\ref{app:attain} completes the proof of Theorem~\ref{thm:range} by analyzing the minimizing sequences.

\subsection{The threshold for nonnegative relaxation}
\label{sec:sign}
A Fourier series links the moments to a lattice of time samples. At equality, nonnegativity forces these samples and their derivatives to vanish.

\begin{theorem}[Deficit and equality]\label{thm:triangle}
For $f\in\A$ with $m_1=1$ one has
\begin{equation}
 v-\tfrac32\ \ge\ \frac{9}{\pi^2}\sum_{n\ge1}
 \frac{f(2\pi n/3)}{n^2}+6\mathbb E (|U|-3)_+\ \ge\ 0.
 \label{eq:deficit}
\end{equation}
At $v=3/2$ the unique density and correlation are
\begin{equation}
 q_0(u)=\frac{(3-|u|)_+}{9},\qquad
 f_0(t)=\sinc^2(3t/2),\qquad
 V(3/2)=\pi/3.
 \label{eq:tri}
\end{equation}
\end{theorem}
\begin{proof}
For $L>0$ write $x=kL+r\ge0$ with $k$ integral and $0\le r<L$. The Fourier series of the second Bernoulli polynomial \cite[Eq.~24.8.1]{DLMFBernoulli} yields
\begin{align}
 x^2-Lx+L^2/6
 &=\frac{L^2}{\pi^2}\sum_{n\ge1}\frac{\cos(2\pi nx/L)}{n^2}
     +D_L(x),\label{eq:bernoulli}\\
 D_L(x)&=k(k-1)L^2+2kLr\ge 2L(x-L)_+ .\nonumber
\end{align}
Indeed, integrating twice by parts gives the cosine coefficients of $r^2-Lr+L^2/6$ on $[0,L]$. The series converges absolutely. Take expectations at $x=|U|$ and $L=3$ to obtain \eqref{eq:deficit}.

Equality at $v=3/2$ forces support in $[-3,3]$ and $f(2\pi n/3)=0$ for every nonzero integer $n$. These are minima, so $f'(2\pi n/3)=0$ as well. Periodize $q$ and $u q(u)$ with period three. Their Fourier coefficients at nonzero integers vanish by these two identities. Their means are $1/3$ and zero, respectively. By uniqueness of Fourier series, for $0<x<3$,
\[
 q(x)+q(x-3)=1/3,\qquad xq(x)+(x-3)q(x-3)=0.
\]
Solving and using continuity gives \eqref{eq:tri}. Conversely $q_0$ has $m_1=1$, $m_2=3/2$ and the stated nonnegative transform.
\end{proof}

\paragraph{The role of a convolution root.}
If $U=Z-Z'$ with independent identically distributed copies, then $m_2=2\operatorname{Var}Z$ and the Gini bound gives $m_1\le 2\sqrt{\operatorname{Var}Z/3}$, with equality for a uniform law \cite{Binh2011}. This representation is an extra restriction. For example, take $\epsilon=1/10$ and
\[
 f(t)=\sinc^2(\epsilon t/2)
       [1+\tfrac12\cos t+\tfrac12\cos(3t)]/2 .
\]
This function belongs to $\mathcal A$. Its density is supported on the five closed intervals of radius $\epsilon$ about $0,\pm1,\pm3$, with all five intervals present. A difference of independent copies would have support equal to the closure of the differences of their support points. Bounded differences imply compact support, which we may translate to have endpoints $0$ and $3+\epsilon$. Every support point and its distance to the right endpoint must lie in the five intervals. This confines all points to within $\epsilon$ of the two endpoints, making a difference of one impossible.

\subsection{A negative lobe forced by the moments}
\begin{appendixprop}[Forced negative part]\label{prop:negative}
Let $f\in\B$ with $0<\Omega_1\le\Omega_2<\infty$. Put $f_-=\max(0,-f)$ and $D_-=\sup_{t\ge0} f_-(t)$. Then
\begin{equation}
 D_-\ge \left(\frac{3}{2\rho^2}-1\right)_+,
 \qquad
 \Omega_2\int_0^\infty f_-(t)\,dt\ge \frac{4\sqrt2}{3} D_-^{3/2}.
 \label{eq:negative}
\end{equation}
For $L>0$ and an integer $N\ge1$, write $B(L)=6(L\Omega_1-\Omega_2^2)/L^2-1$ and $W_N=(6/\pi^2)\sum_{n=1}^N n^{-2}$. Then
\begin{equation}
 \max_{1\le n\le N}f_-(2\pi n/L)
 \ge \frac{[B(L)-(1-W_N)]_+}{W_N}.
 \label{eq:samples}
\end{equation}
\end{appendixprop}
\begin{proof}
Use \eqref{eq:bernoulli} without setting $m_1=1$ or imposing a time sign. Writing $f=f_+-f_-$ and dropping the nonnegative terms $D_L$ and the weighted samples of $f_+$ gives
\[
 \frac6{\pi^2}\sum_{n\ge1}\frac{f_-(2\pi n/L)}{n^2}\ge B(L).
\]
Maximizing the right side gives $L=2\Omega_2^2/\Omega_1$. Alternatively, bound the omitted samples by one to get \eqref{eq:samples}. For $D_->0$, inversion and the Riemann--Lebesgue lemma give $f(t)\to0$, so there is a minimum $f(t_*)=-D_-$ at $t_*>0$. Since $|f''|\le\Omega_2^2$, $f(t)\le-D_-+\Omega_2^2(t-t_*)^2/2$. The interval where this parabola is negative is contained in the positive half-line by $f(0)=1$. Integration proves the area bound. The case $D_-=0$ is immediate.
\end{proof}

Section~\ref{sec:profile} constructs nonnegative correlations for all $v\ge3/2$. The gap construction in Appendix~\ref{sec:free} also gives a sign-changing correlation at each such ratio.

\subsection{Restoring the exact second moment}
\label{sec:profile}
A vanishing amount of spectral mass at large frequencies can carry a finite second moment. The following lemma explains why this affects attainment without changing the infimum.
\begin{lemma}[Relaxation at fixed first moment]\label{lem:closure}
Every $v\ge v_0=3/2$ is feasible and
\begin{equation}
 V(v)=\min\{J:f\in\mathcal A,\ m_1=1,\ m_2\le v\}.
 \label{eq:relax}
\end{equation}
The function $V$ is nonincreasing, convex and continuous on $[v_0,\infty)$.
\end{lemma}
\begin{proof}
The triangle is feasible for the relaxed problem. A bounded second moment ensures tightness of the spectral probabilities and uniform integrability of $|u|$. Under weak convergence $m_1$ is therefore preserved, $m_2$ is lower semicontinuous, and the characteristic functions converge pointwise. Their limit is nonnegative. Fatou's lemma gives lower semicontinuity of $J$, so a minimizing subsequence has a limit with finite $J$. Its spectrum has a density by inversion. This proves existence in \eqref{eq:relax}.

To restore the exact constraint, use $R>1$, $p_R=1/(2R-1)$ and
\[
 g_R(t)=(1-p_R)f_0(t/2)+p_R f_0(Rt).
\]
Then $m_1(g_R)=1$, $m_2(g_R)=v_0[(1-p_R)/4+p_R R^2]\to\infty$, and $J(g_R)\le 2J(f_0)$. Given a relaxed minimizer with $m_2=w<v$, mix in $g_R$ with weight $(v-w)/(m_2(g_R)-w)$. The second moment becomes exactly $v$ and the integral converges to the relaxed value. This also proves feasibility.

Nesting gives monotonicity. Mixing two relaxed minimizers gives convexity, hence continuity in the interior. As $v\downarrow v_0$, the same compactness argument gives lower semicontinuity at $v_0$. Monotonicity supplies the reverse bound.
\end{proof}

\subsection{The departure from the triangular spectrum}
The correlation is unique at the threshold. The next result tells how quickly the smallest possible integral can fall as the moment ratio moves away from it. To see why a fractional power arises, smooth the corner of the triangular density on a scale $t$. Its height changes to first order, whereas normalization cancels the quadratic change in the moment ratio. The converse estimate follows from periodization.

\begin{theorem}[Cube-root law]\label{thm:cube}
For $0<\delta\le1/90$,
\begin{equation}
 \frac{\pi}{54}(90\delta)^{1/3}
 \le \frac{\pi}{3}-V(3/2+\delta)
 \le \frac{\pi}{6}(3\delta)^{1/3}.
 \label{eq:cube}
\end{equation}
In particular $V'_+(3/2)=-\infty$.
\end{theorem}
\begin{proof}
Let $K_h(x)=(1-|x|/h)_+/h$ and $P=3+h$ with $0<h\le1$. The periodization $\sum_k K_h(u-kP)$ has absolutely summable Fourier coefficients $P^{-1}\sinc^2(\pi nh/P)$. Its expectation is at least $1/P$ by $f\ge0$. The central term contributes at most $q(0)$ by \eqref{eq:fourier}. The other translates have disjoint interiors and their sum is bounded by $(|u|-3)_+/h^2$. Hence
\begin{equation}
 q(0)\ge \frac1{3+h}-\frac{\delta}{6h^2}.
 \label{eq:hbound}
\end{equation}
Set $h=(3\delta)^{1/3}$ and use $1/3-1/(3+h)\le h/9$.

For the reverse estimate consider $q_0*K_t$, $t=(90\delta)^{1/3}\le1$. The transform is a product of nonnegative integrable correlations. The first absolute moment $M$, second moment $N$, and central value are
\[
 M=1+t^2/18-t^3/270,\quad N=3/2+t^2/6,\quad
 (q_0*K_t)(0)=1/3-t/27.
\]
Indeed $\int |u+y|q_0(u)\,du=1+y^2/3-|y|^3/27$ for $|y|\le3$, and the first three absolute moments of $K_t$ are $t/3,t^2/6,t^3/10$. For example, if $Y$ has density $K_t$, then $\mathbb E|Y|^j=2t^j/[(j+1)(j+2)]$. Integrating the displayed conditional moment against $K_t$ gives $M$, and independence gives $N$. Divide the frequency by $M$. Then
\[
 N/M^2-3/2=\big[t^3/90-\tfrac32(M-1)^2\big]/M^2\le\delta,
 \qquad J=\pi M(1/3-t/27)\le \pi/3-\pi t/54.
\]
Since $M\ge1$ and $M(1/3-t/27)\le 1/3-t/27+t^2/54\le1/3-t/54$ for $0<t\le1$, Lemma~\ref{lem:closure} gives the desired upper estimate on $V(3/2+\delta)$.
\end{proof}

The exponent in \eqref{eq:cube} is sharp. The two constants leave open the existence and value of a leading asymptotic coefficient. The same scale controls the shape of the spectrum. For $m_1=1$, $v=3/2+\delta$, $0<\delta<1/512$ and $J\le\pi/3$, Appendix~\ref{sec:stability} proves
\begin{equation}
 \|q-q_0\|_1+\|q-q_0\|_\infty=O(\delta^{1/3}).
 \label{eq:endpoint-stability}
\end{equation}
Thus spectral stability at the endpoint holds for every profile satisfying this integral bound, even without exact optimality.

\subsection{Where the two moments improve the bound}
\label{sec:quant}
Write $\mathcal M_p$ for the minimizers normalized by $m_p=1$. The first-moment optimum $C_1$ is reached by $V$ at $v_-$. For $v>v_+$ any minimizing sequence loses a positive second moment in the weak limit (Theorem~\ref{thm:attain}). The second-moment optimum has a different interval of contact with $V$. Comparing the two intervals gives the precise range of strict improvement.
\begin{theorem}[Contact intervals]\label{thm:contact}
Write $[w_-,w_+]=\{m_1(f): f\in\mathcal M_2\}$, $v_a=w_+^{-2}$, $v_b=w_-^{-2}$ and $v_c=(C_2/C_1)^2$. Then
\begin{equation}
 3/2<v_a\le v_b<v_c<v_-\le v_+,
 \qquad V(v_c)=\Gamma C_1 .
 \label{eq:order}
\end{equation}
The exact range of strict improvement is
\begin{equation}
 V(v)>\max\{C_1,C_2/\sqrt v\}
 \quad\Longleftrightarrow\quad
 v\in[3/2,v_a)\ \cup\ (v_b,v_-).
 \label{eq:better}
\end{equation}
In particular this holds for $3/2\le v\le1.501043$ and for $1.23009\le\sqrt v\le1.23085$.
\end{theorem}
\begin{proof}
The image of $\mathcal M_2$ is a compact interval by Lemma~\ref{lem:individual} and uniform integrability of $|u|$. The function
\[
 W(w)=\frac{V(w^{-2})}{w}
      =\min\{J:m_1=w,\ m_2\le1,\ f\in\mathcal A\},
      \qquad 0<w\le\sqrt{2/3},
\]
is convex by mixing. It equals $C_2$ precisely on $[w_-,w_+]$, since $J=C_2$ with $m_2<1$ would contradict the definition of $C_2$. This proves the second contact criterion $V(v)=C_2/\sqrt v$ exactly on $[v_a,v_b]$. The first contact criterion, $V(v)=C_1$ for $v\ge v_-$ and only there, follows from Theorem~\ref{thm:attain}. The triangle gives $Y=\pi/\sqrt6>\pi\sqrt{18/125}\ge C_2$ by the parabolic density trial of Appendix~\ref{sec:comparisonfree}. Equality with the second bound requires $v\le v_c$, while equality with the first requires $v\ge v_c$. At $v_c$ the two relative errors agree for every trial. Theorem~\ref{thm:balance} gives the stated value there, strictly above both separate bounds. This proves \eqref{eq:order} and \eqref{eq:better}.

The first explicit interval follows from Appendix~\ref{sec:comparisonfree}. For the second interval use Appendix~\ref{sec:arith} and $1/0.81295288<1.23009$, $1.23085^2<1.51500578$.
\end{proof}

\paragraph{Gain at the triangular endpoint.}
At $v=3/2$ the stronger separate estimate is $C_2/\sqrt{3/2}$. Theorem~\ref{thm:triangle} therefore gives
\begin{equation}
 \mathcal G(v)=\frac{V(v)}{\max\{C_1,C_2/\sqrt v\}}-1,
 \qquad \mathcal G(3/2)=\frac{\pi}{\sqrt6\,C_2}-1.
 \label{eq:gain47}
\end{equation}
Thus $7.5831\%<\mathcal G(3/2)<7.5834\%$ when expressed as a percentage. At the crossing $v_c$, \eqref{eq:order} gives $\mathcal G(v_c)=\Gamma-1$, between $0.013355\%$ and $0.014122\%$. The two gains refer to different spectra. Neither measures a change in a fluid's viscosity.

\begin{figure}[!htbp]
\centering
\includegraphics[width=\linewidth]{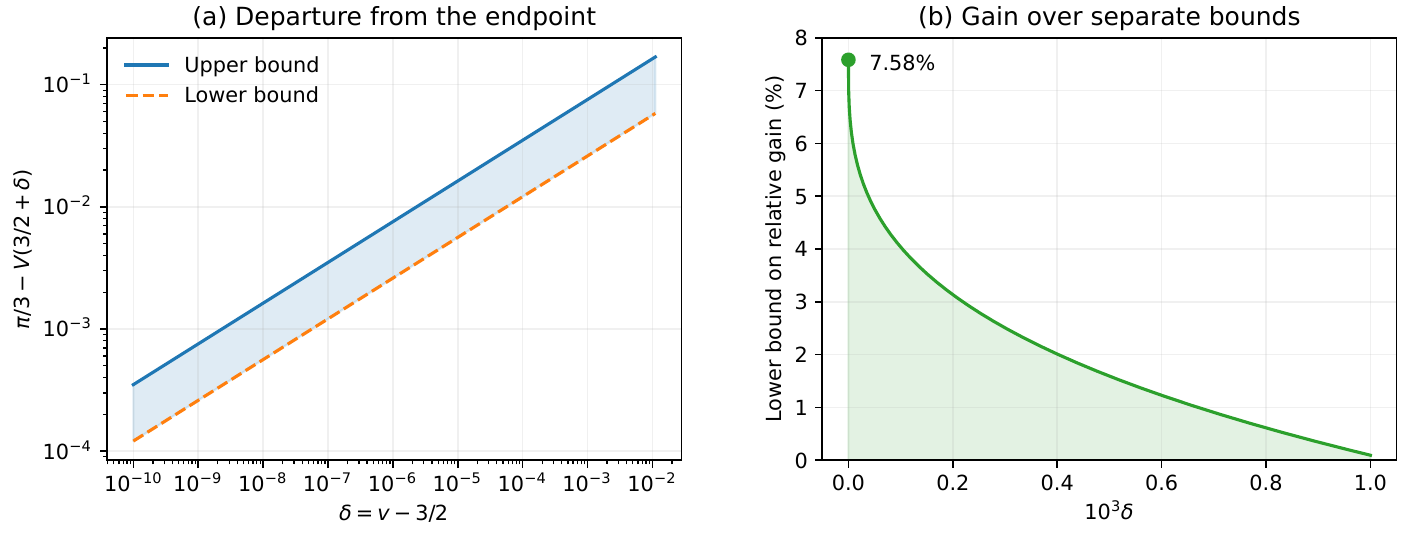}
\caption{The triangular endpoint, with $\delta=v-3/2$. (a) The two sides of \eqref{eq:cube} enclose the decrease in $V$ on logarithmic axes. (b) A lower bound on $\mathcal G$ obtained by substituting $\pi[(3+h)^{-1}-h/18]$ for $V$ and the upper bounds $U_1,U_2$ for the two constants in \eqref{eq:gain47}, where $h=(3\delta)^{1/3}$. The value at zero is the continuous limit. The exact curve between the bounds is unknown.}
\label{fig:endpoint}
\end{figure}

Figure~\ref{fig:endpoint} shows how the endpoint estimates persist away from equality. Table~\ref{tab:gain47} gives uniform bounds on three nested intervals using only the analytic comparisons of Appendix~\ref{sec:comparisonfree} and \eqref{eq:hbound} with a fixed $h$ on each interval.
\begin{table}[!htbp]
\centering
\caption{Uniform lower bounds for $0\le\delta\le\delta_{\max}$. The final column bounds the gain over the stronger individual estimate.}
\label{tab:gain47}
\par\vspace{7pt}
\begin{tabular}{rrrr}
\toprule
$\delta_{\max}$ & $h$ & Lower bound on $V$ & Relative gain \\
\midrule
$10^{-4}$ & 0.07 & 1.01263 & $4.03\%$\\
$5\times10^{-4}$ & 0.12 & 0.98874 & $1.57\%$\\
$10^{-3}$ & 0.15 & 0.97405 & $0.069\%$\\
\bottomrule
\end{tabular}
\end{table}

\par\addvspace{5pt}\noindent\textit{Restrictions on the spectrum.} Restricting $q$ to laws of differences of independent, identically distributed variables gives the same threshold but a strictly larger infimum $V_{\rm diff}(v)>V(v)$ for every $v>3/2$ (Theorem~\ref{thm:diff}).

\subsection{A prescribed long-time tail}
\label{sec:tailmain}
The moments constrain short times. We now ask what additional information about late times changes the optimal integral. Ernst, Hauge and van Leeuwen derived the long-time decay of the kinetic contribution to the shear-viscosity correlation \cite{ErnstHaugeVanLeeuwen1970}. Their later mode-coupling calculation treats the kinetic, potential and cross terms of the Green--Kubo integrands \cite{ErnstHaugeVanLeeuwen1976}. In three dimensions Kovtun and Yaffe \cite[Eq.~(42)]{KovtunYaffe2003} find a $t^{-3/2}$ tail in the connected, symmetrized correlation of the full off-diagonal stress at zero wave number in a scale-invariant fluid. This motivates the exponent. For a quantum system the tail assumption must be checked for the canonical Kubo correlation used in Section~\ref{sec:bounds}. An asymptote alone gives no onset time for a pointwise lower bound.

Use the normalization $m_1=1$ and fix $m_2=v>3/2$, $A>0$ and $\gamma>1$. Among $f\in\A$ with these moments let $V_{\rm as}$ denote the infimum of $J$ under the condition
\[
 \lim_{t\to\infty}t^\gamma f(t)=A .
\]
Let $V_T$ denote the infimum with the additional requirement $f(t)\ge F_T(t)$, where
\begin{equation}
 F_T(t)=
 \begin{cases}
 A|t|^{-\gamma},&|t|\ge T,\\
 0,& |t|<T .
 \end{cases}
 \label{eq:tail-profile}
\end{equation}

\begin{theorem}[Integral cost of a prescribed tail]\label{thm:tail}
For all sufficiently large $T$ the class defining $V_T$ is nonempty. At fixed $v,A,\gamma$,
\begin{equation}
 V_T=V(v)+\frac{A}{\gamma-1}T^{1-\gamma}
                   +O(T^{-\gamma}) \qquad (T\to\infty).
 \label{eq:tailcost}
\end{equation}
The same expansion holds if the pointwise tail inequality is imposed without the asymptotic equality. With the asymptote alone, $V_{\rm as}=V(v)$ and the infimum defining $V_{\rm as}$ is never attained.
\end{theorem}

\begin{proof}
\emph{The lower bound.}
Choose a supporting inequality of Theorem~\ref{thm:support} at $v$. The even, nonnegative time measure $\alpha$ of Theorem~\ref{thm:dual} is independent of $f,T$. It satisfies
\begin{equation}
 J(f)-V(v)\ge\int_{\R}f\,\dd\alpha,\qquad
 \alpha([T,s])=(s-T)/2+O(1) \quad(s\ge T)
 \label{eq:dualtail}
\end{equation}
uniformly in both endpoints, by \textup{(\ref{eq:weak})} and \textup{(\ref{eq:massD})}. Write $C_\alpha$ for a bound on the absolute interval error. If $f\ge F_T$, Tonelli's theorem now gives
\begin{align*}
 \int_{\R} f\,\dd\alpha
 &\ge 2A\int_{[T,\infty)}t^{-\gamma}\dd\alpha(t)
 =2A\gamma\int_T^\infty s^{-\gamma-1}\alpha([T,s])\dd s\\
 &=\frac{A}{\gamma-1}T^{1-\gamma}+O(T^{-\gamma}).
\end{align*}

The error in this evaluation of the dual integral is bounded in absolute value by $2AC_\alpha T^{-\gamma}$, including any atom at $T$.

\emph{A spectral interval for the construction.}
Take a minimizing sequence for $V(v)$ with both moments exact. By Theorem~\ref{thm:attain} a subsequence converges in time $L^1$, even if the limiting spectrum loses second moment. Its spectra converge uniformly, with limiting value $V(v)/\pi>0$ at the origin. Thus there exist $r,\eta_0>0$, independent of $T$, such that the spectra eventually exceed $2\eta_0$ on $[-r,r]$. For each large $T$ take a member within $T^{-\gamma}$ of the infimum and multiply it by $e^{-\sigma_T^2t^2/2}$ for sufficiently small $\sigma_T>0$. Call the result $p_T$. Gaussian convolution converges uniformly on this band for each chosen spectrum. It adds $\sigma_T^2$ to the second moment and changes the first absolute moment by at most $\sigma_T\sqrt{2/\pi}$. Thus
\[
 q_{p_T}\ge\eta_0\ \text{on }[-r,r],\quad
 J(p_T)\le V(v)+T^{-\gamma},\quad
 L(p_T)=\mathbf y+O(T^{-\gamma}),
\]
where $J$ is extended linearly to unnormalized even integrable functions, $\mathbf y=(1,1,v)$ and $L(g)=(g(0),\int |u|q_g(u)\dd u,\int u^2q_g(u)\dd u)$ uses the possibly signed density $q_g(u)=(2\pi)^{-1}\int_{\R}e^{-itu}g(t)\,\dd t$.

\emph{Adding the tail and restoring both moments.}
Lemma~\ref{prop:tail-cost} constructs an even $B_T\ge F_T$ with $t^\gamma B_T(t)\to A$ for each fixed $T$, and
\begin{align*}
 \supp q_{B_T}&\subset[-r,r],&
 \|q_{B_T}\|_\infty&=O(T^{1-\gamma}),\\
 L(B_T)&=O(T^{-\gamma}),&
 J(B_T)&=\frac{A}{\gamma-1}T^{1-\gamma}+O(T^{-\gamma}).
\end{align*}
The signed perturbation is small on a band of strict spectral positivity. Its three moment corrections are smaller by another factor of $T$ than its integral.

Choose three fixed Gaussian-damped correlations $g_i\in\A$ whose moment pairs enclose $(1,v)$ strictly inside their triangle. Indeed the point is interior to $y>3x^2/2$, $x>0$. Lemma~\ref{lem:closure} and dilation give three enclosing pairs, and weak Gaussian damping preserves strict enclosure. For $\lambda=MT^{-\gamma}$,
\[
 \mathbf y-(1-\lambda)L(p_T)-L(B_T)=\lambda \mathbf y+O(T^{-\gamma})
\]
with error independent of $M$ when $0<\lambda<1$. Take $M$ large and fixed. The first coordinate is positive and, upon division by it, the other two lie within $O(1/M)$ of $(1,v)$. The vector is therefore $\sum_i a_i L(g_i)$ with $a_i\ge0$ and $\sum_i a_i=O(T^{-\gamma})$. Set
\[
 f=(1-\lambda)p_T+B_T+\sum_i a_i g_i.
\]
This gives $L(f)=\mathbf y$, preserves the lower bound in time and keeps the prescribed asymptote. On the band the spectrum is bounded below by $(1-\lambda)\eta_0-\|q_{B_T}\|_\infty>0$ for large $T$. Outside the band all contributions are nonnegative. Thus $f\in\A$, and integration proves the matching upper bound with both conditions. Dropping the limit condition preserves the two estimates.

\emph{When the onset is free.}
Since $V(v)\le V_{\rm as}\le V_T$, letting $T\to\infty$ proves equality of the two infima. An optimizer would vanish on $\supp\alpha$ by \eqref{eq:dualtail}. This support meets every sufficiently long interval, whereas the positive asymptote forces eventual strict positivity. This proves nonattainment.
\end{proof}

The contact conditions also restrict how fast an optimizing correlation can decay. For $v>3/2$, Proposition~\ref{prop:common-spectrum} excludes $\int_{\R}e^{a|t|}f(t)\dd t<\infty$ for any $a>0$ at a relaxed minimum. A positive power-law asymptote fails for a different reason, namely the time zeros in \eqref{eq:dualtail}.

To see why a prescribed asymptote need not give the pointwise bound, take $f(t)=(1+t^2)^{-\gamma/2}$. This is a mixture of $e^{-st^2}$ with $s$ gamma-distributed with shape $\gamma/2$ and rate one. It belongs to $\A$ and has $m_2=\gamma$. Its ratio is interior by Theorem~\ref{thm:triangle}. It approaches $t^{-\gamma}$ from below at every positive time. Rescaling to $m_1=1$ preserves this strict inequality with the rescaled coefficient. For example, at $\gamma=2$ the density $q(u)=e^{-|u|}/2$ already gives $m_1=1$ and $v=2$.

For $0<\gamma\le1$ either positive-tail condition contradicts integrability. In two dimensions the formal $t^{-d/2}$ law gives the marginal exponent $\gamma=1$ and a logarithmically divergent integral. Scale dependence of transport in this regime \cite[Sec.~II~E, discussion of Eq.~(42)]{KovtunYaffe2003} lies outside the theorem. At $v=3/2$ the unique correlation has zeros arbitrarily far out, so neither positive-tail requirement is feasible. No uniformity as $v\downarrow3/2$ is asserted in \eqref{eq:tailcost}.

For a physical correlation $F$, put $f(t)=F(t/\Omega_1)$. If the pointwise condition in physical time is $F(s)\ge a s^{-3/2}$ for $s\ge s_0$, then $A=a\Omega_1^{3/2}$, $T=\Omega_1s_0$ and $J(f)=\Omega_1J[F]$. At fixed $G_K,\Omega_1,v,a$ the increase in the infimum of $G_KJ[F]$ over this correlation class is $2G_Ka/\sqrt{s_0}+O((G_K/\Omega_1)T^{-3/2})$. This comparison is between constrained infima. Hydrodynamic asymptotics alone do not certify the pointwise condition or the sign at earlier times.

\section{Fourier adjoint densities and Laue's variance product}
\label{sec:adjoint}
The individual and joint bounds constrain the height $q(0)$ of a density of prescribed spectral width. One can exchange the roles of the correlation and the spectrum. Under this exchange the two central heights have a fixed product, so the inequalities for $C_1$ and $C_2$ become uncertainty inequalities.

For an admissible $q$, define the Fourier adjoint $\widetilde q=f/\int_{\mathbb R} f$. In angular frequency units put
\begin{equation}
 \Lambda=\inf_q\operatorname{Var}(q)\operatorname{Var}(\widetilde q),
 \label{eq:laue-definition}
\end{equation}
where both variances are finite. Here the Fourier transform acts on densities directly. In the usual wave-function uncertainty principle the densities are squared moduli of amplitudes. The standard Gaussian has variance product one. Attainment and the reduction to self-adjoint densities are classical. In the proofs of Lemma~3.1 and Theorem~3.4, Dreier~\cite{Dreier1996} credits Pfannschmidt and Ro{\ss}berg, respectively. In 1999 Ehm, Gneiting and Richards \cite{EhmGneitingRichards1999} obtained an upper bound of $0.8567\ldots$ using a compactly supported convolution root. Laeng and Morpurgo \cite{LaengMorpurgo1999} derived an upper bound of $0.85673673\ldots$ from a sharp inequality involving $L^1$ norms. Dreier, Ehm, Gneiting and Richards~\cite{DreierEhmGneitingRichards2001} subsequently obtained $0.543<\Lambda<0.85024$. Goenner~\cite[Satz~3.99]{Goenner2008} reports $0.543<\Lambda<0.8502370053$, citing Dreier and Androshchuk. We first derive a lower bound directly from the correlation-time inequalities. Appendix~\ref{app:laue} then uses Fourier invariance to refine both sides of the historical interval.

\subsection{Separate bounds for the two densities}
\begin{corollary}[Moment products of adjoint densities]
\label{cor:adjoint_uncertainty}
Let $q$ be a probability density whose characteristic function $f(t)=\int_{\mathbb R}e^{itu}q(u)\,\mathrm du$ is nonnegative and integrable. Use the continuous representative of $q$, put $Q=q(0)$, and define
\[
\widetilde q(t)=\frac{f(t)}{2\pi Q},\qquad
M_p(q)=\left(\int_{\mathbb R}|u|^p q(u)\,\mathrm du\right)^{1/p}.
\]
For $r,s\in\{1,2\}$,
\begin{equation}
M_r(q)M_s(\widetilde q)\geq\frac{2C_rC_s}{\pi}.
\label{eq:adjoint_general_bound}
\end{equation}
In particular, the Laue constant $\Lambda$, the infimum of the variance product over such adjoint pairs, satisfies
\begin{equation}
\Lambda\geq\frac{4C_2^4}{\pi^2}>0.81861053.
\label{eq:laue_lower}
\end{equation}
The first absolute moments satisfy
\begin{equation}
m_1(q)m_1(\widetilde q)
\geq\frac{2C_1^2}{\pi}>0.59765297.
\label{eq:adjoint_first_lower}
\end{equation}
\end{corollary}
\begin{proof}
The characteristic function is real, so $q$ is even. Fourier inversion gives $Q=(2\pi)^{-1}\int f>0$ and shows that $\widetilde q$ is an even probability density. Its characteristic function is $q(u)/Q$, which is nonnegative and integrable. Both characteristic functions therefore satisfy the assumptions of the corresponding universal moment inequalities, after frequency dilation. For finite moments this gives
\[
\pi Q\,M_r(q)\geq C_r,\qquad
\frac{M_s(\widetilde q)}{2Q}\geq C_s.
\]
Multiplication proves Eq.~\eqref{eq:adjoint_general_bound}. If one moment is infinite the inequality holds in the extended sense; the other moment is positive for a probability density. For $r=s=2$, evenness identifies the second moments with variances, and squaring then taking the infimum proves Eq.~\eqref{eq:laue_lower}. The numerical inequalities use the lower endpoints of Theorem~\ref{thm:individual} proved in Appendix~\ref{sec:arith} and a rational upper enclosure for $\pi$.
\end{proof}

The ratio $C_2/C_1$ need not be a lower bound for $M_2(q)/M_1(q)$. Indeed $q(u)=(1-|u|)_+$ has characteristic function $[\sin(t/2)/(t/2)]^2$, $m_1=1/3$ and $m_2=1/6$. Its ratio $\sqrt{3/2}$ is strictly below $C_2/C_1$. Convolution with a sufficiently narrow centered Gaussian preserves this strict inequality by moment convergence and gives finite moments of every order on both sides.

\subsection{The constraint imposed by Fourier adjunction}
The proof of \eqref{eq:laue_lower} bounds the two factors separately. For equality, both characteristic functions would have to minimize $J\Omega_2$. The Fourier relation prevents even simultaneous approximation to this minimum. Indeed, for an adjoint pair of finite variance, Proposition~\ref{prop:adjointprice} gives
\begin{equation}
 \max\{\pi q(0)M_2(q),\,\pi\widetilde q(0)M_2(\widetilde q)\}
 \ge \sqrt{\pi/2}\,\Lambda^{1/4}>1.2013647>C_2 .
 \label{eq:adjoint-gap}
\end{equation}
The two products in \eqref{eq:adjoint-gap} refer to the same moment order on different densities. In Theorem~\ref{thm:separation} the two orders refer to a single density.

To obtain the strict numerical comparison, we first equalize the variances by reciprocal dilation. This reduces the problem to minimizing the second moment of a Fourier-invariant density. Theorem~\ref{thm:newlaue} and its proof in Appendix~\ref{app:laue} give $0.84422892102<\Lambda<0.84495025205$. Appendix~\ref{app:structure} describes the zeros of the minimizers and the accuracy of finite Hermite trials.

\section{Conclusion}
The optimal bounds $C_1/\Omega_1$ and $C_2/\Omega_2$ on the integral time of a nonnegative correlation have different minimizers even after dilation. Every first-moment minimizer has finite variance.

The ratio $v=(\Omega_2/\Omega_1)^2$ tests the sign assumption. Below $3/2$ a negative lobe is unavoidable. At equality, nonnegativity forces the triangular spectrum. Above the threshold $V(v)$ initially decreases with exponent $1/3$ and eventually equals $C_1$. Whether the constant branch begins at the last ratio admitting a minimizer, that is, whether $v_-=v_+$, remains open.

The joint bound $\eta\ge G_K V(v)/\Omega_1$ improves on both separate bounds in two intervals. The relative gain is about $7.58\%$ at the triangular endpoint and $\Gamma-1$ at the crossing. The sign and moment hypotheses must be checked for each physical system. For correlations that change sign, \eqref{eq:negative_time_bound} accounts for the negative area.

At fixed interior moments a positive integrable power-law asymptote leaves the infimum unchanged but precludes attainment. Requiring the corresponding lower bound from time $T$ raises the infimum by the area of that bound to leading order.

The same moment inequalities apply to a density and its Fourier adjoint. The resulting lower bound on Laue's variance product can be strengthened because the two densities cannot simultaneously approach the $C_2$ optimum. The common zeros of Fourier-invariant minimizers exclude finite Hermite expansions, although nonnegative finite expansions approximate the minimum.

The exact values of $C_1,C_2,\Gamma$ and $\Lambda$ and the uniqueness of their normalized minimizers remain open.

\section*{Acknowledgments}
{\raggedright\noindent This work was supported by the National Research Foundation of Korea (Grant No. 2016R1A3B1908660) and the DeepTech TIPS Program (Grant No. RS-2025-25461650).\par}

\noindent The authors used ChatGPT (OpenAI) to assist with literature searches, exploration of proof strategies and trial functions, and code development and testing. The checks described in Section~\ref{sec:individual} included comparing the rational inputs with the coefficients used by the programs and repeating the Fourier interpolation test with a second implementation. The authors take full responsibility for the arguments, references and conclusions.

\section*{Data availability statement}
The rational inputs for all certificates are provided as supplementary data files. The verification programs are available from the corresponding author upon reasonable request.

\clearpage
\appendix
\makeatletter
\let\originalsectionformat\@seccntformat
\renewcommand{\@seccntformat}[1]{%
  \ifcsname appformat@#1\endcsname
    \csname appformat@#1\endcsname
  \else
    \originalsectionformat{#1}%
  \fi}
\newcommand{\appformat@section}{Appendix~\thesection.\enspace}
\makeatother
\setstretch{1.00}
\numberwithin{theorem}{section}
\renewcommand{\theHtheorem}{app.\Alph{section}.\arabic{theorem}}
\renewcommand{\theHsection}{app.\Alph{section}}
\numberwithin{equation}{section}
\section{Attainment and the range at fixed moments}\label{app:attain}
We complete the proof of Theorem~\ref{thm:range}. We first allow either sign in time and then determine when a nonnegative correlation attains the lower endpoint in Table~\ref{tab:range}.
\subsection{Spectra with unrestricted time sign}
\label{sec:free}
Normalize $m_1=1$. Then $v-1=\operatorname{Var}(|U|)>0$ because $U$ has a density. Conversely fix $v>1$ and choose $0<h<1/2$ so small that $1+h^2/6<v$. For the triangular density $K_h(u)=(1-|u|/h)_+/h$ write
\[
 Q_{a,h}(u)=\tfrac12[K_h(u-a)+K_h(u+a)].
\]
Its transform $\sinc^2(ht/2)\cos(at)$ is integrable, and its second moment is $a^2+h^2/6$. Its first absolute moment is $a$ for $a\ge h$ and $h/3$ for $a=0$.

Take $a=1/2$ or $a=0$, and write $\alpha$ for the corresponding first absolute moment. With $0\le\theta<1$, put
\begin{equation}
 b=\frac{1-\theta\alpha}{1-\theta},\qquad
 q=\theta Q_{a,h}+(1-\theta)Q_{b,h}.
 \label{eq:free}
\end{equation}
Here $b\ge1$ and $m_1=1$. As $\theta$ increases from zero to one, $m_2=h^2/6+\theta a^2+(1-\theta)b^2$ varies continuously from $1+h^2/6$ to infinity. Choose $\theta$ so that $m_2=v$. For $a=1/2$ the spectrum vanishes near zero, giving $J=0$. For $a=0$ the same moment equation implies $1-\theta=(1-\theta h/3)^2/(v-h^2/6)$, so $\theta\to1-1/v>0$ as $h\downarrow0$. Hence $J=\pi\theta/h\to\infty$. Mixing densities with the same two moments fills the intervening values. This proves the middle column of Table~\ref{tab:range}.

\subsection{A constant lower bound and loss of the second moment}
\begin{lemma}[The individual optima]\label{lem:individual}
For $p=1,2$ let $\mathcal M_p$ be the minimizers of $J$ in $\A$ with $m_p=1$. These sets are nonempty, convex and compact for weak convergence of the spectral probabilities. The minimizers satisfy
\begin{equation}
 m_2<2,\quad m_3\le2m_2\quad(f\in\mathcal M_1),\qquad
 m_4\le3\quad(f\in\mathcal M_2).
 \label{eq:m3}
\end{equation}
\end{lemma}
\begin{proof}
Bounded $m_p$ gives tightness. As in Lemma~\ref{lem:closure}, a weak limit along a minimizing subsequence has $J\le C_p$ and $m_p\le1$. Both quantities are strictly positive, by continuity at zero and absolute continuity of the spectrum. A strict inequality in either would give $Jm_p^{1/p}<C_p$ by dilation. This proves attainment and compactness. Convexity follows by mixing.

For $f\in\mathcal M_p$ set $h(t)=f(t)+\epsilon[f(t+s)+f(t-s)]/2$ with $0\le\epsilon<1$. The spectral density is $q(u)(1+\epsilon\cos(su))$, so both positivity conditions hold. Apply minimality to $h/h(0)$ and raise the product ratio to power $p$. For $U$ of density $q$ this gives
\[
 \frac{(1+\epsilon)^p(1+\epsilon\E[|U|^p\cos(sU)])}
 {(1+\epsilon f(s))^{p+1}}\ge1 .
\]
Differentiating from the right at zero yields
\[
 \E[|U|^p(1-\cos(sU))]\le(p+1)\E[1-\cos(sU)].
\]
For $p=1$ integrate against $s^{-2}\dd s$ on $(0,\infty)$. Tonelli and the absolute moment identity \cite{Brown1972} give $m_2\le2$. The slack before integration tends to one as $s\to\infty$ by the Riemann--Lebesgue lemma, so $m_2<2$. Both problems now have finite second moment. Divide by $s^2$ and let $s\to0$. Fatou on the left and dominated convergence on the right give $m_{p+2}\le(p+1)m_2$.
\end{proof}

\begin{theorem}[Constant branch and exact attainment]\label{thm:attain}
There is a nonempty compact interval
\begin{equation}
 [v_-,v_+]=\{m_2(f): f\in\mathcal M_1\}\subset(3/2,2).
 \label{eq:attainment-interval}
\end{equation}
Then $V$ decreases strictly on $[3/2,v_-]$ and equals $C_1$ precisely for $v\ge v_-$. The infimum in \textup{(\ref{eq:V})} is attained if and only if $3/2\le v\le v_+$.

For any sequence in \textup{(\ref{eq:V})} with $J_n\to V(v)$ there is a subsequence with weak spectral limit $q$ solving \textup{(\ref{eq:relax})}. Along that subsequence $f_n\to f$ in $L^1$ and
\begin{equation}
 \lim_{R\to\infty}\lim_{n\to\infty}
 \int_{|u|>R}u^2q_n(u)\,du=v-m_2(q).
 \label{eq:defect}
\end{equation}
For $v\ge v_-$ the set of possible defects is exactly $[\max(0,v-v_+),\,v-v_-]$. For $v<v_-$ only zero is possible.
\end{theorem}
\begin{proof}
The uniform third moment bound in \eqref{eq:m3} makes $m_2$ continuous on $\mathcal M_1$. Its image is a compact interval by convexity. The triangle cannot minimize $X$ by \textup{(\ref{eq:cube})}. Now \textup{(\ref{eq:relax})} equals $C_1$ exactly when the feasible set meets $\mathcal M_1$. Before this occurs, any relaxed minimizer with slack could be improved by mixing in a small amount of a member of $\mathcal M_1$. Thus its second moment equals $v$. The same mixing argument at any larger bound gives strict decrease up to $v_-$. On the constant branch the infimum is attained exactly when $v$ belongs to the image interval.

Subsequence compactness follows as in Lemma~\ref{lem:closure}. Since the nonnegative limit has integral $V(v)$, convergence in $L^1$ follows by integrating $\min(f_n,f)$. In particular $q_n\to q$ uniformly by inversion. Subtract the convergent truncated second moments from $v$ to get \eqref{eq:defect}. The possible values of $m_2(q)$ on the constant branch are $[v_-,\min(v,v_+)]$. Each is realized as a subsequential limit by the construction in Lemma~\ref{lem:closure}, including a constant sequence in the zero-defect case.
\end{proof}

\subsection{Strict convexity before the constant branch}
\label{sec:ratio_dual}
\begin{theorem}[Supporting inequalities]\label{thm:support}
Let $v>3/2$, $z=V(v)$ and let $-d$ be any subgradient of $V$ at $v$. Then $d\ge0$. With $b=z-2dv$ and $c=2z-dv$, for $f\in\A$ with finite $m_2$,
\begin{equation}
 J+b m_1+d m_2\ge c,\qquad
 V(w)\ge \sup_{a>0}a(c-ba-da^2w)\quad(w\ge3/2).
 \label{eq:support}
\end{equation}
The second inequality is tight at $w=v$. The profile is strictly convex on $[3/2,v_-]$.
\end{theorem}
\begin{proof}
By dilation, the relaxed value at $m_1=x>0$, $m_2\le y$ is $\Phi(x,y)=x^{-1}V(y/x^2)$ on $y\ge3x^2/2$. Mixing proves joint convexity. Apply $V(r)\ge z-d(r-v)$ inside this expression at $(x,y)=(1+h,v+k)$. Expansion of the resulting smooth lower bound gives
\[
 \Phi(1+h,v+k)\ge z+(-z+2dv)h-dk+O((|h|+|k|)^2).
\]
Apply this inequality on the segment from $(1,v)$ to any feasible $(x,y)$, divide by the segment parameter and let it tend to zero. Convexity gives $\Phi(x,y)\ge c-bx-dy$ globally. Evaluate at $(a,a^2w)$ to obtain \eqref{eq:support}. At $a=1$ the lower bound is the supporting line $z-d(w-v)$. Since
\[
 \left.\frac{d}{da}\big[a(c-ba-da^2w)\big]\right|_{a=1}
    =c-2b-3dw=3d(v-w),
\]
if $d>0$ and $w\ne v$ a small change of $a$ in the direction of the derivative increases the bound strictly. Hence $V(w)>z-d(w-v)$. At any interior $v<v_-$, every subgradient is bounded above by the negative secant slope $(V(v_-)-V(v))/(v_--v)$. This excludes any nontrivial affine segment there.
\end{proof}

The same weight $W(u)=b|u|+du^2$ will yield the measure used for the tail bound and the common spectral zeros in Appendix~\ref{sec:dual}.

\subsection{The upper end of the range}
Fix $v>v_0$ and $a\in(0,1)$ and set
\[
 b=1+\frac{v/v_0-1}{1-a},\qquad
 p=\frac{b-1}{b-a},\qquad
 f_a(t)=p f_0(at)+(1-p)f_0(bt).
\]
The two-point distribution of the scale has mean one and variance $(1-a)(b-1)=v/v_0-1$. Thus $f_a\in\A$ has $m_1=1$, $m_2=v$ and $J(f_a)=(\pi/3)[p/a+(1-p)/b]$. As $a\downarrow0$, the weight $p$ tends to $1-v_0/v>0$, so $J(f_a)$ is unbounded. For any $x>V(v)$, choose a trial at the same two moments with integral below $x$ and mix it with $f_a$ of integral above $x$. The mixture attains $x$. Together with Theorems~\ref{thm:triangle}, \ref{thm:attain} and~\ref{thm:support}, this completes the proof of Theorem~\ref{thm:range}.

\section{Certificates for the moment bounds}\label{sec:residual}
The five rows in Section~\ref{sec:joint} are indexed by $i=1,\ldots,5$. For $i=5$ include $eu^3$ in $R_i$ and $em_3$ in \textup{(\ref{eq:mixed_identity})}, as specified there. The supplementary files \texttt{first.json}, \texttt{second.json}, \texttt{mixed.json}, \texttt{balance.json} and \texttt{escape.json} give the nodes and weights for rows 1--5, respectively. The entries of \texttt{x} and \texttt{a} are paired by index. The fields \texttt{b1}, \texttt{b2} and \texttt{b3} multiply $H_T(u)$ from \eqref{eq:certificate-kernels}, $u^2$ and $u^3$, respectively, with $e=0$ when \texttt{b3} is absent. All decimal coefficients are exact rationals.

\subsection{Global sign of a residual}\label{sec:verify_joint}
\paragraph{Reduction to bounded intervals.}
Put $P(u)=bu+du^2+eu^3$. We verify $P'(U),P''(U),e\ge0$, so $P$ is nondecreasing on $[U,\infty)$. For $u\ge U$ the integral representation of $H_T$ gives
\[
 R(u)\ge P(U)-c-\sum_j a_j-\frac1U-\frac{2|b|}{\pi T}.
\]
The rows follow Section~\ref{sec:joint} in order. The lower bounds are rounded down. A leaf is one accepted interval after subdivision. The compact interval is $[0,U]$.
\begin{center}\small
\begin{tabular}{rrrrrr}
\toprule
$T$ & $U$ & Nodes & Leaves & Compact lower bound & Tail lower bound\\
\midrule
70  &75&142&5310&$5.14\times10^{-9}$&$2.605$\\
155 &17&198&2697&$8.35\times10^{-10}$&$17.217$\\
50  &27&82&1390&$5.24\times10^{-9}$&$34.351$\\
83 &28&134&2371&$1.34\times10^{-8}$&$48.304$\\
70 &70&140&4950&$7.61\times10^{-10}$&$10.461$\\
\bottomrule
\end{tabular}
\end{center}

\paragraph{Local polynomials.}
In the scaled variable $z=Tu=j+y$, take $j=0,\ldots,TU-1$ and $0\le y\le1$. Set $S(z)=\sin(z)/z$, $A(z)=\cos z+z\operatorname{Si}(z)$ and $\xi_i=x_i/T$. Then
\[
 R(z/T)=TS(z)+\frac{2b}{\pi T}A(z)+dz^2/T^2+ez^3/T^3-c
         -\sum_i a_i\cos(\xi_i z),\quad A''=S .
\]
All $\xi_i$ are in $(0,1]$. From $S(z)=\int_0^1\cos(tz)\,dt$ one has $|S^{(n)}|\le1/(n+1)$. The polynomial through degree 17 at the left endpoint has uniform truncation error at most
\[
 E=\frac{1}{18!}
 \left(\frac T{19}+\frac{2b}{17\pi_- T}+\sum_i a_i\right)
\]
with $\pi_-$ the lower rational Machin bound. For $j>0$, the Taylor coefficients $S_k$ at $j$ follow from $jS_k+S_{k-1}=\sin^{(k)}(j)/k!$ with $S_{-1}=0$. At zero use the Maclaurin coefficients of $S$. Starting with $A(0)=1$ and $A'(0)=0$, propagate via
\begin{align*}
 A'(j+1)&=A'(j)+\sum_{k=0}^{37}\frac{S_k}{k+1}+\varepsilon_1,\\
 A(j+1)&=A(j)+A'(j)+\sum_{k=0}^{37}\frac{S_k}{(k+1)(k+2)}
      +\varepsilon_0 ,
\end{align*}
where $|\varepsilon_i|\le1/38!$. The coefficients of $A$ on each cell then follow by two integrations of $S$.

\paragraph{Fixed-point error.}
We use integers in units $h=10^{-52}$. We bracket $\pi$ by the 50- and 51-term sums for each arctangent in Machin's formula $\pi=16\arctan(1/5)-4\arctan(1/239)$. We check that the bracket widths for $\pi$ and $2b/(\pi T)$ are below $h$. The rotations $e^{i\xi}$ for $\xi=1,\xi_i$ use degree 45, with each component error below $2h$ including rounding. Each subsequent complex multiplication rounds its components down. If $e_j$ bounds the Euclidean error of the running pair, then $e_{j+1}\le(1+3h)e_j+5h$ and $e_0=0$. Thus $e_j<2\times10^{-47}$ for $j\le20000$. Since $j\ge1$ in the recurrence for $S_k$, each of its at most 38 steps adds at most $2\times10^{-47}+2h$ of error. All $S_k$ errors are below $10^{-44}$. Each propagation sum, including truncation and rounding, adds less than $10^{-42}$ error. Over at most 20000 steps the resulting errors in $A'$ and $A$ are below $10^{-37}$ and $10^{-32}$. Here $|A'|\le z$ and $|A|\le1+z^2/2$ also bound the effect of rounding the prefactor. With $T\le200$, $|b|,|d|,e\le2$, at most 500 cosine terms and $\sum_i a_i<250$, the resulting error of the degree-17 polynomial on $[0,1]$ is less than $10^{-20}$. Indeed each cosine coefficient uses a precomputed $a_i\xi_i^k/k!$ with error below $h$, and each dot product is accumulated exactly before division. We subtract an upward rounding of $E+10^{-20}$ from the constant term.

\paragraph{Sign on every cell.}
For coefficients $p_k$ of the resulting lower polynomial the degree-17 Bernstein coefficients are $\sum_{k=0}^i p_k\binom{i}{k}/\binom{17}{k}$. We round down and bisect by midpoint de Casteljau subdivision, again rounding down. Nonnegative Bernstein basis functions sum to one, so the least lower coefficient on a leaf bounds the entire leaf from below. The recursion must succeed on both children. Thus the procedure certifies the continuum signs without assuming where the local minima lie.

\subsection{Upper bounds from splines}\label{sec:spline-primal}
Let $B$ denote the density of a sum of four independent uniform random variables on $[-1/2,1/2]$. Direct convolution gives
\[
 B(u)=\frac{1}{6}\begin{cases}
 4-6u^2+3|u|^3,&|u|\leq 1,\\
 (2-|u|)^3,&1<|u|\leq 2,\\
 0,&|u|>2.
 \end{cases}
\] Its characteristic function is $[\sin(t/2)/(t/2)]^4$ and its variance is $1/3$. For integers $c_j\geq0$, let $P(z)=\sum_{j=0}^N c_j T_j(z)$, where $T_j(\cos t)=\cos(jt)$, and put
\[
 h(t)=\left(\frac{\sin(t/2)}{t/2}\right)^4 P(\cos t),\qquad
 q_h(u)=\tfrac12\sum_{j=0}^N c_j[B(u-j)+B(u+j)].
\]
Then $h$ is the Fourier transform of $q_h\geq0$ and $h\in L^1$. Write $M=\sum_jc_j$ and $A=q_h(0)=(4c_0+c_1)/6$. The moments $B_p=\int_{\mathbb R}|u|^p q_h(u)\,\mathrm du$ are
\[
 B_1=\sum_j jc_j+\frac{28c_0+c_1}{60},
 \qquad B_2=\sum_j j^2c_j+\frac{M}{3}.
\]
Indeed $\int |u+j|B(u)\,\mathrm du$ equals $7/15$ at $j=0$, $1+1/60$ at $j=1$ and $j$ for every integer $j\geq2$. Thus if $P\geq0$ on $[-1,1]$ and $M>0$, the function $h(t/(B_p/M)^{1/p})/M$ has $m_p=1$ and belongs to $\A$. Using the Fourier inversion formula $\int_0^\infty h(t)\dd t=\pi q_h(0)$ gives the upper bound $\pi A B_p^{1/p}/M^{1+1/p}$ on $C_p=\inf_{f\in\A,m_p=1}J(f)$.

The files \texttt{spline1.json}, \texttt{spline2.json} and \texttt{joint.json} give the vectors $(c_0,\ldots,c_N)$ for $p=1$, $p=2$ and the joint trial, respectively, including zero entries. Generate $P$ by the Chebyshev recurrence and form
\[
 (1+y)^N P\left(\frac{1-y}{1+y}\right)=\sum_{k=0}^N r_k y^k.
\]
The degree-$N$ Bernstein coefficients of $P(1-2s)$ on $[0,1]$ are $r_k/\binom Nk$, by substituting $y=s/(1-s)$ and using continuity at $s=1$. Multiply all coefficients by the least common multiple of $\binom Nk$ for $0\leq k\leq N$. On a cell with any nonpositive coefficient, subdivide at the midpoint by de Casteljau's algorithm. Rounding each average $\lfloor(a+b)/2\rfloor$ down preserves lower bounds at every stage because the weights are nonnegative. Positive lower coefficients on all leaves prove $P>0$ everywhere. For the integral, we verify $(\pi_+ A)^p B_p<U_p^p M^{p+1}$ with a rational upper bound for $\pi$ obtained from Machin's formula and the 22- and 23-term alternating sums for each arctangent. The two trials give the following bounds.
\begin{center}
\begin{tabular}{rrrrr}
\toprule
$p$ & $N$ & Leaves & Maximum depth & $U_p$\\
\midrule
1 & 248 & 334 & 19 & 0.968918055\\
2 & 204 & 251 & 19 & 1.192147776\\
\bottomrule
\end{tabular}
\end{center}

The joint vector gives degree 225, with 286 leaves at depth at most 20. For $g=1.00014122$ it satisfies $\pi_+ A B_1<g L_1 M^2$ and $(\pi_+ A)^2 B_2<(g L_2)^2 M^3$. The proof of the lower endpoints $L_p$ below uses only the individual upper bounds and the residual tests.

\subsection{Integrated residuals and cross-moment bounds}\label{sec:arith}
Write $l_1=0.96891217$ and $l_2=1.19214549$ for the preliminary lower bounds from rows 1 and 2. For $\mathcal M_1$, Lemma~\ref{lem:individual} gives $m_3\le2m_2$. Row 5 therefore gives
\begin{equation}
 m_2<\frac{U_1+b_5-c_5}{0.000558}<v_{\rm cap}:=1.544433 .
 \label{eq:precap}
\end{equation}
Only these preliminary estimates enter the following density bounds.

By the modulation inequalities \eqref{eq:modulation}, a minimizing density in $\mathcal M_2$ dominates $E_2(r)=(l_2/\pi)(\sqrt{8/(2+r^2)}-1)_+$ for $r\ge0$. For $\mathcal M_1$, set $Q=q(0)$ and $\Delta(r)=2\int_0^r(r-u)q(u)\,\dd u$ as in Section~\ref{sec:individual}. For a sharper estimate than $\Delta(r)\le Qr^2$, take $\tau=5/4$ and $P_6(t)=\sum_{k=0}^3(-v_{\rm cap})^k t^{2k}/(2k)!$. On $[0,\tau]$, \eqref{eq:precap} and the cosine comparison \cite[Theorem~1]{MatysiakSzablowski2001} imply $f(t)\ge\cos(\sqrt{v_{\rm cap}}t)\ge P_6(t)>0$. The polynomial is decreasing here and $P_6(\tau)>0$. For $i=1,\ldots,4$ let $w_i=\int_0^\tau t^{2i}P_6(t)\dd t$. Fourier inversion gives
\[
 Q-q(u)\ge\frac1\pi\int_0^\tau P_6(t)(1-\cos(tu))\dd t
 \ge\frac1\pi\sum_{i=1}^4\frac{(-1)^{i+1} w_i u^{2i}}{(2i)!}.
\]
The global Taylor inequalities used here follow by successively integrating $\cos x\le1$ twice, reversing the comparison at each step. Integrating the density upper bound in $\Delta$ gives
\[
 \Delta(r)\le \frac{U_1}{\pi}r^2+
 \frac2\pi\sum_{i=1}^4\frac{(-1)^iw_i r^{2i+2}}{(2i+2)!}
 \le P(r):=\sum_{i=0}^4 p_i r^{2i+2},
\]
where each coefficient is rounded upwards and
\[
 10^{12}(p_0,p_1,p_2,p_3,p_4)=
 (308417000000,-6450000000,143000000,-2200000,24600).
\]
On $[0,3]$ this polynomial is increasing because $p_0+18p_1+4\cdot 9^3p_3>0$. Consequently the nonincreasing function
\begin{equation}
 E_1(r)=\frac{l_1}{\pi}\left(\frac{4}{2+P(r)}-1\right)_+
                \mathbf1_{[0,3]}(r)
 \label{eq:e1}
\end{equation}
is a lower bound for $q$ on $\mathcal M_1$. In particular $E_1(2.73)>0$.

\paragraph{Evaluation.}
For an individual minimizer, the density of $f(at)$ is $q(u/a)/a$. Let $L_{ij}(y)$ be the degree-17 lower polynomial from Appendix~\ref{sec:verify_joint} on $T_i u=j+y$, $0\le y\le1$. It already includes the downward correction to its constant term. Nonnegativity of the true residual and monotonicity of $E_p$ give
\begin{align}
 \int_{\R} R_i(|u|)\frac{q(u/a)}a\dd u
 &\ge \frac{2}{a T_i}\sum_{j=0}^{3T_i-1}
 E_p\!\left(\frac{j+1}{aT_i}\right)
 \left(\int_0^1 L_{ij}(y)\dd y\right)_+ > g_i .
 \label{eq:gain}
\end{align}
Only $0\le |u|\le3$ is used. An integral of a polynomial is evaluated by dividing its coefficient of degree $k$ by $k+1$ and summing. The following choices give the indicated strict lower estimates. Use a mesh of $10^{-12}$ for the envelopes, rounding down $l_p/\pi_+$, the square root in $E_2$ and the final product. All subsequent algebra is rational.
\begin{center}
\begin{tabular}{rrrrl}
\toprule
Row $i$ & $p$ & $a$ & $10^{12}g_i$ & Quantity bounded\\
\midrule
1 & 1 & 1.000222 & 110600 & $C_1$\\
2 & 2 & 0.999977 & 14240 & $C_2$\\
3 & 1 & 1.000024 & 54200 & $v_-$\\
4 & 2 & 1.229695 & 40000 & $\min_{\mathcal M_2}m_1$\\
5 & 1 & 1.000252 & 303900 & $v_+$\\
\bottomrule
\end{tabular}
\end{center}
With $c_i'=c_i+g_i$, \textup{(\ref{eq:mixed_identity})} applied after dilation yields the following inequalities, with $a$ taken separately from each row,
\begin{align*}
 C_1&>a(c'_1-b_1a)>L_1:=0.968912329,\\
 C_2&>a(c'_2-d_2a^2)>L_2:=1.192145520,\\
 v_-&>\frac{c'_3-b_3a-U_1/a}{d_3a^2}>1.51500578,\\
 \min_{\mathcal M_2}m_1&>\frac{c'_4-d_4a^2-U_2/a}{b_4a}>0.81295288,\\
 v_+&<\frac{U_1/a+b_5a-c'_5}{-d_5a^2-2e_5a^3}<1.543769 .
\end{align*}
In the last line $m_3\le2m_2$ and the denominator is positive. These increases of $c_i$ hold on the stated classes after dilation. The original $c_i$ must be used in the pointwise tests for arbitrary spectra.

\section{Supporting measures and long-time tails}\label{sec:dual}
\subsection{Duality at a fixed ratio}
For $v>3/2$ fix a supporting inequality $J+b m_1+d m_2\ge c$ at $v$ from Theorem~\ref{thm:support} and set $W(u)=b|u|+du^2$. Either $d>0$ with $b$ of either sign or $d=0$, $b=V(v)>0$. The weight is bounded below, continuous and coercive. We use the full-axis Fourier transform $\widehat g(t)=\int e^{-itu}g(u)\dd u$, extended by duality. Define
\[
 \lambda_W=\inf_{f\in\A}\{J+\textstyle\int Wq\}.
\]
Only moments with nonzero coefficients in $W$ are required to be finite. The supporting inequality gives $\lambda_W\ge c$. When $d=0$ the bound extends to infinite second moment, since a zero slope gives $V(v)=C_1$ and $J+C_1m_1\ge C_1/m_1+C_1m_1\ge2C_1=c$. Now take any relaxed minimizer at $v$ and put $w=m_2\le v$. Then
\[
 c\le J+b+dw=V(v)+b+dw=c-d(v-w)\le c .
\]
Thus $d(v-w)=0$ and every relaxed minimizer attains the same weighted minimum $\lambda_W=c$.

\begin{theorem}[Positive measures at the optimum]\label{thm:dual}
The number $\lambda_W$ is the largest $\lambda$ admitting even nonnegative tempered measures $\alpha$ in time and $\beta$ in frequency such that
\begin{equation}
 \widehat \alpha+\beta=\pi\delta_0+(W-\lambda)\dd u
 \qquad\text{in }\mathcal S'(\R).
 \label{eq:dual}
\end{equation}
One such pair satisfies $\alpha([y-1,y+1])=O(1)$ and $\beta([y-1,y+1])=O(1+|W(y)|)$. For any maximizing pair and every minimizing $f$,
\begin{equation}
 \supp \alpha\subseteq\{f=0\},\qquad
 \supp \beta\subseteq\{q_f=0\}.
 \label{eq:contact}
\end{equation}
\end{theorem}

\begin{proof}
\emph{Testing the identity.}
Take $q$ admissible with finite weighted moment. With $G_\epsilon$ the centered Gaussian probability density of variance $\epsilon$, set
\[
 \psi_\epsilon=G_\epsilon*(q\,e^{-\epsilon u^2/2}),\qquad
 \widehat\psi_\epsilon(t)=e^{-\epsilon t^2/2}(G_\epsilon*f)(t).
\]
Both functions are nonnegative. Gaussian damping gives finite absolute moments of all orders before convolution, and Gaussian convolution then gives Schwartz regularity. They converge pointwise to $q$ and $f$, respectively, by continuity, boundedness and the approximate identity property. With the full-axis transform used here the two masses satisfy
\[
 \int\psi_\epsilon=\widehat\psi_\epsilon(0)\longrightarrow1,
 \qquad
 \int\widehat\psi_\epsilon=2\pi\psi_\epsilon(0)
 \longrightarrow 2\pi q(0)=2J .
\]
Also $\int W\psi_\epsilon\to\int Wq$ by dominated convergence, using $|u+\sqrt\epsilon z|^s\le C_s(|u|^s+|z|^s)$ only for powers present in $W$ and $0<\epsilon\le1$. Testing \eqref{eq:dual} gives the right side $\pi\psi_\epsilon(0)+\int W\psi_\epsilon-\lambda\int\psi_\epsilon$. Its limit is $J+\int Wq-\lambda$. Fatou's lemma on the two nonnegative measure terms gives
\begin{equation}
 \int f\dd \alpha+\int q\dd \beta
 \le J+\int Wq-\lambda .
 \label{eq:weak}
\end{equation}
This proves weak duality. At equality of the two optimal values, continuity and nonnegativity imply \eqref{eq:contact} for each minimizer with the same pair of measures.

\emph{Finite problems.}
In the finite approximations $\mu$ denotes an even probability on the full axis. For $T>0$ put $K_T(u)=\int_0^T\cos(tu)\dd t$. Minimize $\int(K_T+W)\dd\mu$ over even probability measures satisfying $f_\mu(t_j)=\int\cos(t_j u)\dd\mu\ge0$ for a finite set $S=\{t_j\}$. Denote the minimum by $c(T,S)$. It exists by tightness of sublevel sets, since $K_T\ge-T$ and $W$ is coercive. There are $a_j\ge0$ such that
\begin{equation}
 R_{T,S}(u)=K_T(u)+W(u)-c(T,S)-\sum_j a_j\cos(t_j u)\ge0.
 \label{eq:finite}
\end{equation}
Indeed, replacing the right sides of the constraints by $y_j$ gives a convex, coordinatewise nondecreasing value function finite near zero by the feasible measure $\delta_0$. A supporting subgradient at zero \cite[Theorem~23.4]{Rockafellar1970} is nonnegative. In its supporting inequality take $y_j=\cos(t_ju)$ and the feasible probability $(\delta_u+\delta_{-u})/2$.

For fixed $T$, enlarge $S$ through nested finite sets with dense union in $[0,\infty)$. Compactness of the sublevels and continuity of the constraints show that the values increase to $c_T$, the minimum subject to nonnegativity at every time. On that class $\int K_T\dd\mu=\int_0^T f_\mu$ increases with $T$. Minimizers for $c_T$ satisfy $\int W\dd\mu\le\lambda_W$. Take a subsequential weak limit $\mu$. For each $T_0>0$, bounded continuity of $K_{T_0}$ and lower semicontinuity of the moment give
\[
 \int_0^{T_0}f_\mu(t)\dd t+\int W\dd\mu\le\lim_{T\to\infty}c_T\le\lambda_W .
\]
Letting $T_0\to\infty$ gives $f_\mu\in\A$ by monotone convergence and proves $c_T\uparrow\lambda_W$. Choose $T_n\to\infty$ and $S_n$ with $c_n=c(T_n,S_n)\to\lambda_W$.

\emph{Passage to measures.}
Put $\alpha_n=\sum_j a_j(\delta_{t_j}+\delta_{-t_j})/2$ and $\beta_n=R_{T_n,S_n}\dd u$. Thus $\widehat \alpha_n+\beta_n=(K_{T_n}+W-c_n)\dd u$. For any nonnegative even Schwartz $v$ with $\widehat v\ge0$,
\[
 0\le\int\widehat v\dd \alpha_n+\int v\dd \beta_n
 \le \pi v(0)+\int(W+|c_n|)v.
\]
Here $\int K_{T_n}v=\int_0^{T_n}\widehat v\le\pi v(0)$. With $G(u)=e^{-u^2/2}$ take first $v(u)=G(u)(1+\cos(yu))$. Its transform dominates $\widehat G(t-y)/2$, so the mass of $\alpha_n$ on $[y-1,y+1]$ is bounded independently of $y,n$. Next take $v(u)=2G(u)+G(u-y)+G(u+y)$, whose transform is nonnegative. It gives the claimed local bound for $\beta_n$ uniformly in $n$.

Here the weight is bounded below and $|W(u)|\le C(1+|W(y)|)$ on $|u-y|\le 1$ even for $b<0$. The same polynomial estimate integrated against a translated Gaussian gives the required bound. Extract a simultaneous vague limit along a subsequence. The interval bounds pass to the limit by testing on slightly larger open intervals. They control the tails of every Schwartz test by a summable series over unit intervals, so convergence holds in tempered distributions. Since $K_{T_n}\dd u\to\pi\delta_0$ by Fourier inversion, the limit gives \eqref{eq:dual} with $\lambda=\lambda_W$.
\end{proof}

\paragraph{Completeness of the finite tests.}
The same limit of finite minima proves that the supremum of $c'-b'-d'v$ over tests $K_T(u)+b'|u|+d'u^2-\sum_j a_j\cos(t_ju)\ge c'$ with $a_j,d'\ge0$ equals $V(v)$. Indeed, integration gives one inequality. For $v>3/2$ take $b'=b,d'=d$ above and use \eqref{eq:finite} with $c'\to c=V(v)+b+dv$. At $3/2$ use right continuity of $V$ and $d'\ge0$. For the individual problems repeat the finite-minimum argument with $W(u)=(C_p/p)|u|^p$. Its minimum is $(1+1/p)C_p$, by minimizing $C_p m_p^{-1/p}+(C_p/p)m_p$ over $m_p>0$ and using Lemma~\ref{lem:individual}. Subtracting $C_p/p$ gives precisely the finite-test supremum asserted in Section~\ref{sec:individual}.

\subsection{Interval mass and contact}
Fix an optimal pair $\alpha,\beta$ with the local bounds of Theorem~\ref{thm:dual}. Write $\beta=\beta_{\rm at}+\beta_{\rm c}$ for its atomic and atomless parts. Here $\beta_{\rm c}$ may be singular with respect to Lebesgue measure. Since $q_f(0)=J/\pi>0$ at a minimizer, $\beta$ vanishes on a neighbourhood of zero. The atom at zero of $\widehat \alpha$ therefore has mass $\pi$, whereas all its other atoms have nonpositive coefficients. This sign information controls both zero sets.

Take a nonnegative even Schwartz probability kernel $K$ whose smooth Fourier transform is supported in the gap about zero in $\supp\beta$. For instance normalize the square of the inverse transform of a smooth real even bump of sufficiently small support. Equation~\eqref{eq:dual} gives
\[
 (K*\alpha)(t)=\frac12+\frac{1}{2\pi}\int e^{itu}\widehat K(u)(W(u)-c)\dd u
          =\frac12+O((1+t^2)^{-1}).
\]
The second distributional derivative of the compactly supported multiplier is a finite measure, including the possible atom from $|u|$. The remainder is integrable with an $L^1$ bound independent of the interval. Integration over an arbitrary bounded interval $I$ now gives
\begin{equation}
 \alpha(I)=|I|/2+O(1).
 \label{eq:massD}
\end{equation}
Indeed replacing $\alpha$ by $K*\alpha$ changes the mass by at most $\int K(y)\alpha(I\mathbin{\triangle}(I-y))\dd y$. The symmetric difference lies in two intervals of length at most $|y|$, giving an integrable bound $C K(y)(1+|y|)$. Endpoint atoms are uniformly bounded as well. In particular every sufficiently long interval meets the common time zero set. With this optimal dual pair, every admissible $f$ at $m_1=1$, $m_2=v$ satisfies $\int f\dd \alpha\le J(f)-V(v)$ by \eqref{eq:weak}, since $c=V(v)+b+dv$.

\paragraph{Atoms of the contact measure.}
\begin{lemma}\label{lem:atom}
The entire atomic part satisfies $\beta_{\rm at}(\R)\le\pi$.
\end{lemma}
\begin{proof}
Take an even nonnegative smooth compactly supported probability density $\phi$ with $0\le\widehat\phi\le1$ and $\widehat\phi(\xi)<1$ for $\xi\ne0$. One can convolve an even smooth probability bump with itself. Then $g=\alpha*\phi\ge0$ and
\begin{equation}
 \widehat g=\nu=\pi\delta_0+\widehat\phi(W-\lambda_W)\dd u-\widehat\phi\,\beta .
 \label{eq:smooth}
\end{equation}
This is a finite signed measure because of the rapid decay of $\widehat\phi$. Hence for each real $\xi$,
\[
 \lim_{L\to\infty}\frac1L\int_0^L g(t)e^{-it\xi}\dd t
 =\frac{\nu(\{\xi\})}{2\pi},
\]
by bounded convergence in the inverse Fourier integral.

For a nonempty finite set $E$ of nonzero atoms of $\beta$, form the sets of distinct frequencies
\[
 P_N=\left\{\sum_{\xi\in E} k_\xi \xi : k_\xi\in\mathbb Z,\ |k_\xi|\le N\right\}.
\]
Their cardinalities grow at most polynomially, so along some subsequence $\#P_{N-1}/\#P_N\to1$ (a fixed loss at every step would imply exponential growth). Average $g(t)|\sum_{\omega\in P_N}e^{it\omega}|^2/\#P_N$ on $[0,L]$ and let $L\to\infty$ for fixed $N$. All nonzero differences contribute nonpositively. For $\xi\in E$, each $\omega\in P_{N-1}$ gives the pair $(\omega+\xi,\omega)\in P_N^2$. Thus, after multiplication by $2\pi$,
\[
 0\le\frac1{\#P_N}\sum_{\omega,\omega'\in P_N}
 \nu(\{\omega-\omega'\})
 \le\pi-\frac{\#P_{N-1}}{\#P_N}
       \sum_{\xi\in E}\widehat\phi(\xi)\beta(\{\xi\}).
\]
Pass to that subsequence and then shrink $\phi$ to a point so that $\widehat\phi(\xi)\to1$ on $E$. Taking the supremum over finite $E$ proves the bound.
\end{proof}

\paragraph{An obstruction to compact spectral support.}
Choose $\phi$ as above with support in $(-r,r)$. The contribution of the atoms to the inverse transform of~\eqref{eq:smooth} is at least
\[
 d_\phi=\frac{\pi-\int\widehat\phi\dd \beta_{\rm at}}{2\pi}>0.
\]
Strictness follows from Lemma~\ref{lem:atom}, $\beta(\{0\})=0$ and $\widehat\phi<1$ off zero. Write $h$ for the inverse transform of the remaining finite atomless signed measure $\nu_{\rm c}$. The following uniform form of the mean-square argument in Wiener's lemma \cite{CunyEisnerFarkas2019} follows directly from Fubini:
\begin{equation}
 \sup_a\frac1L\int_a^{a+L}|h(t)|^2\dd t
 \le\frac1{4\pi^2}\iint
 \min\left\{1,\frac{2}{L|u-v|}\right\}
 \dd|\nu_{\rm c}|(u)\dd|\nu_{\rm c}|(v)\ \longrightarrow\ 0 .
 \label{eq:wiener}
\end{equation}
On the right we define the kernel to equal one on the diagonal, which has zero product measure. On $\{\dist(t,\supp \alpha)\ge r\}$ we have $g(t)=0$ and hence $|h(t)|\ge d_\phi$. Chebyshev's inequality and \eqref{eq:contact} show that for the common time zero set $Z_t$ of all minimizers of $\lambda_W$ and every fixed $r>0$,
\[
 \lim_{L\to\infty}\sup_a L^{-1}
 |\{t\in[a,a+L]:\dist(t,Z_t)\ge r\}|=0 .
\]

Suppose one such spectrum were supported on $[-M,M]$. Then $|f^{(n)}|\le M^n$. For $n$ distinct positive zeros in $(0,R]$, interpolation at these zeros evaluated at zero, or repeated Rolle's theorem, gives
\[
 1=|f(0)|\le\frac{(MR)^n}{n!}\le(eMR/n)^n .
\]
Thus there are at most $eMR$ positive zeros up to $R$. On the other hand, for any fixed $r>0$ their $r$-neighbourhoods must cover length $(1-o(1))R$ in $[r,R-r]$. At least $(1-o(1))R/(2r)$ distinct zeros are needed. Choosing $2reM<1$ gives a contradiction.

\subsection{Common spectral zeros and time decay}
\begin{proposition}[Common spectral zeros]\label{prop:common-spectrum}
Fix the supporting weight $W$ of this section. For every $\varepsilon>0$ and all sufficiently large $|x|$, the interval
\[
 \left(x-\frac{\pi+\varepsilon}{W(x)},\,
       x+\frac{\pi+\varepsilon}{W(x)}\right)
\]
contains uncountably many common zeros of the spectral densities of all minimizers of $\lambda_W$. Each such minimizer satisfies $\int_{\R} e^{a|t|}f(t)\dd t=\infty$ for every $a>0$. Both conclusions apply in particular to the relaxed minimizers at $v$.
\end{proposition}
\begin{proof}
For $h>0$ set $\psi_h(v)=(1-|v|/h)_+$. This tent has integral $h$ and nonnegative transform $h[\sin(ht/2)/(ht/2)]^2$. Testing~\eqref{eq:dual} with the difference of the tent centred at $x$ and the one at zero yields, for $|x|>h$,
\begin{equation}
 \int\psi_h(u-x)\dd \beta(u)
 \ \ge\ \int\psi_h(u)\dd \beta(u)-\pi+
 \int_{\R}\psi_h(v)[W(x+v)-W(v)]\dd v .
 \label{eq:tent}
\end{equation}
Indeed the real part of the transformed difference is $(\cos(xt)-1)\widehat\psi_h(t)\le0$. To justify this test, convolve each tent with the same even smooth compactly supported approximate identity with nonnegative transform. The sign is preserved. Pass to the limit on the measure side by uniform convergence on a fixed compact set.

Fix $\varepsilon>0$ and take $h=(\pi+\varepsilon)/W(x)$. Uniformly on $|v|\le h$, the ratio $[W(x+v)-W(v)]/W(x)$ tends to one as $|x|\to\infty$. The right side of \eqref{eq:tent} is at least $\varepsilon+o(1)$. Meanwhile $\beta_{\rm at}((x-h,x+h))\to0$ by Lemma~\ref{lem:atom}. We conclude that
\begin{equation}
 \liminf_{|x|\to\infty} \beta_{\rm c}\big((x-h,x+h)\big)\ge\varepsilon .
 \label{eq:continuous}
\end{equation}
For all sufficiently large $|x|$ the interval therefore carries positive atomless mass and meets $\supp \beta$ in an uncountable set. By \eqref{eq:contact} the same set is contained in the zero set of every minimizing spectrum. If $\int e^{a|t|} f(t)\dd t<\infty$ for some $a>0$, Fourier inversion extends $q$ holomorphically to $|\operatorname{Im}u|<a$. A single such bounded interval supplies a finite accumulation point of real zeros. The identity theorem would then give $q\equiv0$, contrary to $q(0)=J/\pi>0$. Every relaxed minimizer at $v$ attains $\lambda_W$, as shown at the beginning of this section.
\end{proof}

\subsection{A bandlimited majorant}\label{sec:tailupper}
For the upper estimate in Theorem~\ref{thm:tail} use $F_T$ from \eqref{eq:tail-profile}, $L$ and $q_g$ as defined in Section~\ref{sec:tailmain}.
\begin{lemma}[Majorant with small signed moments]\label{prop:tail-cost}
For every fixed $r>0$ there are even integrable $B_T\ge F_T$ with $\supp q_{B_T}\subset[-r,r]$ and $\lim_{t\to\infty}t^\gamma B_T(t)=A$ for each $T$. As $T\to\infty$,
\begin{align*}
 J(B_T)&=\frac{A}{\gamma-1}T^{1-\gamma}+O(T^{-\gamma}),\\
 \|q_{B_T}\|_\infty&=O(T^{1-\gamma}),\qquad
 L(B_T)=O(T^{-\gamma}).
\end{align*}
The constants may depend on $r,A,\gamma$. The density $q_{B_T}$ may have either sign.
\end{lemma}
\begin{proof}
\emph{A majorant with fixed bandwidth.}
We need a one-sided approximation, as in the Beurling--Selberg problem \cite{CarneiroLittmannVaaler2013}. Choose a nonnegative even Schwartz probability kernel $K$ with Fourier support in $[-r,r]$, for instance the normalized square of the inverse transform of a nonzero real even bump in $(-r/2,r/2)$. Let $\nu_T=|\dd F_T|$ be the total variation measure, with atoms $AT^{-\gamma}$ at $\pm T$ and density $\gamma A|t|^{-\gamma-1}$ outside $[-T,T]$. Its total mass is $4AT^{-\gamma}$. Choose a nonnegative even integrable function $E$ with Fourier support in $[-r,r]$ such that
\[
 E(x)\ge \int_{|y|\ge|x|}K(y)\dd y,\qquad
 E(x)=O((1+|x|)^{-2m}),\quad 2m>\gamma+1 .
\]
For integer $m$ with this property take a large multiple of
\[
 \sinc^{2m}(\xi x)+
 \sinc^{2m}(\xi x+\pi/2)+\sinc^{2m}(\xi x-\pi/2),
 \qquad 0<2m\xi<r .
\]
Each summand has the indicated bandwidth by convolution of interval densities. The sum is bounded below by $c(1+|x|)^{-2m}$ since sine and cosine have no common zeros and their even powers have a positive lower bound in sum.

For every $t$, bound $|F_T(t)-F_T(t-y)|$ by the variation on the closed segment between the two points and integrate against $K(y)$. Indeed, a point $x$ on the segment must satisfy $|t-x|\le |y|$, so its weight is at most $\int_{|y|\ge|t-x|}K(y)\dd y$. Using closed segments includes the jumps at $\pm T$. Tonelli gives
\[
 |F_T(t)-(K*F_T)(t)|\le (E*\nu_T)(t).
\]
Thus $B_T=K*F_T+E*\nu_T$ majorizes the floor, and
\begin{align}
 \|B_T\|_\infty&=O(T^{-\gamma}),&
 J(B_T)&=\frac{A}{\gamma-1}T^{1-\gamma}+O(T^{-\gamma}).
 \label{eq:major}
\end{align}
For the integral, $K*F_T$ has the same mass as $F_T$, whereas the additional term has mass $4A\|E\|_1T^{-\gamma}$. Both are even. For the uniform bound use $\|K\|_1\|F_T\|_\infty+ \|E\|_\infty\nu_T(\R)$. Here $J$ denotes the half-line integral also for unnormalized functions. For each fixed $T$, $E*\nu_T=O_T(t^{-\gamma-1})$ at infinity. Split the convolution into $|x|<t/2$ and its complement in the measure variable and use respectively the decay of $E$ and the density of $\nu_T$ for $t>2T$. In particular $0\le B_T-F_T\le2E*\nu_T$ pointwise. This proves $t^\gamma B_T(t)\to A$ without interchanging the limits in $T$ and $t$.

\emph{Size of the spectral corrections.}
The signed spectral density $b_T=\widehat B_T/(2\pi)$ is supported in $[-r,r]$ and has norm $\|b_T\|_\infty=O(T^{1-\gamma})=o(1)$. To show $L(B_T)=O(T^{-\gamma})$, note that its first coordinate is bounded by \eqref{eq:major}. Choose a smooth compactly supported cutoff equal to one on $[-r,r]$. Its inverse transform reproduces $B_T$ by convolution, so $\|B_T''\|_\infty=O(T^{-\gamma})$ by \eqref{eq:major}. This controls the last entry. For the middle entry use
\[
 \int |u|b_T(u)\dd u=\frac2\pi\int_0^\infty
 \frac{B_T(0)-B_T(t)}{t^2}\dd t .
\]
The formula follows by absolute Fubini since $b_T$ is bounded with compact support. Use evenness and the second derivative bound below one, and the uniform bound thereafter.
\end{proof}

\section{Endpoint estimates and difference spectra}\label{app:end}
\subsection{Spectral stability at the triangular endpoint}\label{sec:stability}
Assume $f\in\A$, $m_1=1$, $m_2=3/2+\ell^3$, $0<\ell<1/8$ and $J\le\pi/3$. With constants independent of the spectrum, we prove
\[
 \|q-q_0\|_\infty+\|q-q_0\|_1\le C\ell,\qquad
 q_0(u)=(3-|u|)_+/9 .
\]

\paragraph{A smoothed central value.}
Let $t_n=2\pi n/3$, $K_\ell(x)=(1-|x|/\ell)_+/\ell$, $w(t)=\sinc^2(\ell t/2)$ and $Q=K_\ell*q$. The Bernoulli identity \textup{(\ref{eq:bernoulli})} gives
\begin{equation}
 \sum_{n\ne0}\frac{f(t_n)}{n^2}
 +\int_{|u|>3}(|u|-3)q(u)\dd u
 +\int_{|u|>4}u^2q(u)\dd u\le C\ell^3 .
 \label{eq:BernS}
\end{equation}
Indeed, writing $x=3k+r$ with $0\le r<3$, the remainder $D_3(x)=9k(k-1)+6kr$ is at least $6(x-3)_+$ and also at least $x^2-3x$ since $r^2-3r\le0$. Its expectation plus the nonnegative cosine sum equals $\ell^3$.

Periodize $K_\ell$ with period $3+\ell$. All Fourier coefficients are nonnegative. Taking the expectation against $q$ gives at least $1/(3+\ell)$ because $f\ge0$. The off-centre tents are bounded in sum by $(|u|-3)_+/\ell^2$, hence
\[
 1/3-C\ell\le Q(0)\le q(0)\le 1/3.
\]
Since $f\ge0$ and $0\le w\le1$, inversion yields
\begin{align}
 \|q-Q\|_\infty&\le q(0)-Q(0)\le C\ell,\label{eq:qclose}\\
 \int_{\R}\min(t^2,\ell^{-2}) f(t)\dd t&\le C/\ell .\label{eq:cutmoment}
\end{align}
For the second line use $1-w(t)\ge c\min(\ell^2t^2,1)$, by Taylor expansion at zero, strict inequality $w(t)<1$ elsewhere and decay at infinity.

\paragraph{Derivatives at the lattice.}
We claim that
\begin{equation}
 \sum_{n\ne0} w(t_n)|f'(t_n)|\le C\ell .
 \label{eq:deriv}
\end{equation}
Put $M_n=2f(t_n)+\sup_{|s|\le1}|f''(t_n+s)|$. Taylor's inequality in the direction opposite to the derivative, at distance $\sqrt{2f(t_n)/M_n}\le1$, gives $|f'(t_n)|^2\le 2f(t_n) M_n$. At a zero use $f'(t_n)=0$. Choose a real even smooth cutoff $0\le\chi\le1$, equal to one on $[-4,4]$ and compactly supported. The part of $f''$ with multiplier $-u^2\chi(u)$ is a convolution of $f$ with a Schwartz kernel. The rest is uniformly $O(\ell^3)$ by \eqref{eq:BernS}. Consequently
\[
 M_n\le 2 f(t_n)+ C\int_{\R}\frac{f(y)}{(1+|y-t_n|)^6}\dd y+C\ell^3.
\]
Let $a_n=n^2 w(t_n)^2$ for $n\ne0$. Then $a_n\le C\min(n^2,\ell^{-4}n^{-2})$, $\sum a_n\le C\ell^{-3}$ and $\sup n^2a_n\le C\ell^{-4}$. Also
\[
 \sum_{n\ne0}\frac{a_n}{(1+|y-t_n|)^6}
 \le C(1+\min(y^2,\ell^{-2})).
\]
This follows by bounding $a_n$ separately by $C\ell^{-2}$ and by $C(y^2+|y-t_n|^2)$, then summing over the separated lattice. Thus $\sum a_n M_n\le C/\ell$ by \eqref{eq:BernS}, \eqref{eq:cutmoment} and $J\le\pi/3$. Cauchy--Schwarz applied to $\sum w(t_n)\sqrt{2 f(t_n)M_n}$, with factors $\sqrt{f(t_n)}/|n|$ and $\sqrt{2a_n M_n}$, proves \eqref{eq:deriv}.

\paragraph{Two periodized identities.}
Write $P=K_\ell*(u q(u))$. The periodizations of $Q$ and $P$ with period three satisfy, uniformly in $x$,
\[
 \sum_{k\in\mathbb Z} Q(x+3k)=1/3+O(\ell),\qquad
 \sum_{k\in\mathbb Z} P(x+3k)=O(\ell).
\]
Their nonconstant Fourier coefficients have moduli $w(t_n)f(t_n)/3$ and $w(t_n)|f'(t_n)|/3$. The first sum of moduli is $O(\ell)$ by $w(t_n)\le C/(\ell n)^2$ and \eqref{eq:BernS}. The second uses \eqref{eq:deriv}. On one period $0\le x\le3$, the sum of the absolute tails $|k|>N$ is bounded by $\ell^{-1}\int_{|u|\ge3N-\ell}(1+|u|)q(u)\dd u$ because the translated kernel supports are disjoint. For each fixed $\ell$ this tends uniformly to zero, so Fourier uniqueness gives the identities everywhere.

For $x\in[0,3]$ only $k=0,-1$ are needed up to $O(\ell)$. Indeed the total absolute contribution of centres with $|x+3k|\ge3+2\ell$ is bounded by
\[
 \ell^{-1}\int_{|u|\ge3+\ell}(1+|u|)q(u)\dd u=O(\ell)
\]
using \eqref{eq:BernS}. The remaining omitted centres lie within $2\ell$ of $\pm3$. At $x=0$ the first identity and the central lower bound give $Q(3)=O(\ell)$. For $|s|\le2\ell$,
\[
 Q(3+s)+Q(3-s)\le 2Q(3)+2[Q(0)-Q(s)]=O(\ell),
\]
by inversion, $1-\cos(st)\le C\min(\ell^2t^2,1)$ and \eqref{eq:cutmoment}. Each summand is nonnegative, and $|P(y)-yQ(y)|\le\ell Q(y)$. For $|y|\ge3+2\ell$ one can bound $Q(y)$ directly by $\ell^{-1}\int_{|u|\ge3+\ell}q(u)\dd u=O(\ell)$. Together these estimates give $Q(y)=O(\ell)$ everywhere outside $[-3,3]$. It follows that
\[
 Q(x)+Q(x-3)=1/3+O(\ell),\qquad
 xQ(x)+(x-3)Q(x-3)=O(\ell).
\]
Solving gives $Q(x)=(3-x)/9+O(\ell)$ for $0\le x\le3$. Evenness and \eqref{eq:qclose} prove the uniform bound. The $L^1$ estimate follows on $[-3,3]$ by integration and outside by conservation of total mass.

\subsection{Analytic comparison near the endpoint}\label{sec:comparisonfree}
We prove the first explicit interval of Theorem~\ref{thm:contact} and the estimates in Table~\ref{tab:gain47} without optimized coefficients. If $g$ is a probability density in $L^2$ and $Z,Z'$ are independent with that density, the law of $Z-Z'$ has correlation $|\widehat g|^2$, with $J=\pi\int g^2$. For the second moment take
\[
 g(u)=\tfrac34(1-u^2)_+,\qquad
 \int g^2=\tfrac35,\qquad \E Z^2=\tfrac15.
\]
This gives $C_2\le\pi\sqrt{18/125}$. For the first moment use $g(u)=(\pi/8)\cos(\pi u/4)\mathbf1_{\{|u|\le2\}}$. Its distribution function on the support is $G(u)=[1+\sin(\pi u/4)]/2$. Integrating the probability that a point separates the two draws gives $\E|Z-Z'|=2\int G(1-G)=1$ and $\int g^2=\pi^2/32$.

Thus $C_1\le\pi^3/32$. The larger upper bound at $v=3/2$ is $\pi\sqrt{12/125}$, which gives a relative gain of at least $5\sqrt{15}/18-1$. Write $D_h(v)=1/(3+h)-(v-3/2)/(6h^2)$, so $V(v)\ge\pi D_h(v)$ by \textup{(\ref{eq:hbound})}. Put $r=1501043/10^6$ and $s=1501233/10^6$. The needed rational comparisons are
\[
 r\left(\frac{20}{63}-\frac{1043}{135000}\right)^2
 >\frac{18}{125},\qquad
 \frac{25}{79}-\frac{1233}{153600}>
 \frac{1}{32}\left(\frac{355}{113}\right)^2 .
\]
The first compares $rD_{3/20}(r)^2$ with $18/125$. Since $\sqrt v D_{3/20}(v)$ has derivative of the sign of $D_{3/20}(v)-v/[3(3/20)^2]<0$, this comparison holds throughout $[3/2,r]$. The second gives $D_{4/25}(s)>\pi^2/32$, using $\pi<355/113$. Hence $V(v)>C_1$ up to $s$ and $v_->s$. This proves strict improvement up to $r$ over both individual bounds. For each row of Table~\ref{tab:gain47}, use $v=3/2+\delta_{\max}$ in the decreasing function $D_h$ with the listed $h$. The lower bounds for $V$ and the gain are respectively $\pi D_h(v)$ and $D_h(v)/\sqrt{12/125}-1$.

\subsection{The complete bound for differences of independent copies}
\label{sec:diff}
The Gini comparison in Section~\ref{sec:sign} gives the same threshold in a smaller class. Does the restriction affect the optimal integral above the threshold? Let $V_{\rm diff}(v)$ denote the infimum in \textup{(\ref{eq:V})} with $q$ additionally required to be the law of $Z-Z'$ for independent draws from a common distribution. Integrability of $f=|\widehat g|^2$ forces this distribution to have an $L^2$ density $g$ by Plancherel, since the characteristic function of the generating distribution is square integrable. Finite $m_2$ permits centering it. Write
\[
 D(g)=\E|Z-Z'|,\qquad
 r(g)=2\operatorname{Var}(Z)/D(g)^2,\qquad
 H(g)=\pi D(g)\int g^2 .
\]
Then $r=v$ and $H=X$. The next result gives the full restricted bound by a one-parameter family of elementary densities. Only nonnegative probability roots are considered. General convolution roots of positive-definite functions may have changing sign \cite{EhmGneitingRichards2004}.

\begin{theorem}[Difference spectra]\label{thm:diff}
Set $v_{\rm cos}=8-64/\pi^2$. For $-\pi^2/4\le a<\infty$ let $g_a$ be the probability density proportional on $[-1,1]$ to
\begin{equation}
 \begin{cases}
 \cos(\sqrt{-a}\,x)-\cos\sqrt{-a},& a<0,\\
 1-x^2,& a=0,\\
 \cosh\sqrt a-\cosh(\sqrt a\,x),& a>0 ,
 \end{cases}
 \label{eq:family}
\end{equation}
and zero elsewhere. Then $r(g_a)$ decreases continuously and strictly from $v_{\rm cos}$ to $3/2$ as $a$ increases, with the uniform density as the limiting member. The bound is
\begin{equation}
 V_{\rm diff}(r(g_a))=H(g_a),\qquad
 V_{\rm diff}(v)=\pi^3/32\quad(v\ge v_{\rm cos}).
 \label{eq:rootcurve}
\end{equation}
For $3/2\le v<v_{\rm cos}$ the value is strictly above $\pi^3/32$. Up to translation and scaling of the generating law, the minimizer is unique for $3/2\le v\le v_{\rm cos}$. There is no minimizer for $v>v_{\rm cos}$. Furthermore,
\begin{equation}
 V(v)<V_{\rm diff}(v)\quad(v>3/2),\qquad
 \inf_{v\ge3/2+\epsilon}\big[V_{\rm diff}(v)-V(v)\big]>0
 \quad(\epsilon>0).
 \label{eq:rootgap}
\end{equation}
\end{theorem}
\begin{proof}
On the interior of its support $g=g_a$ satisfies $g''=ag-b$ for a constant $b\ge0$, positive except at the cosine endpoint. For example, when $a>0$ the constant is $a\cosh\sqrt a$ times the normalization factor. When $a<0$ it is $(-a)\cos\sqrt{-a}$ times that factor. Let $y$ be the quantile of $g$, and $x$ that of a centered competing density $p$ scaled to $D(p)=D(g)$.

For a uniform random variable $S$ on $(0,1)$, $x(S)$ has density $p$. Using two independent uniforms gives $D(p)=2\int_0^1(2s-1)x(s)\dd s$. Also $x'=1/p(x)$ almost everywhere, by differentiating $F_p(x(s))=s$ at points where both derivatives exist. The exceptional set is null by monotonicity and the law of $x(S)$. Thus $\int p^2=\int_0^1 1/x'(s)\dd s$.

Set $w=g(y)^2$. Then $w'=2g'(y)$ is bounded and $w$ vanishes at both endpoints. Convexity of the reciprocal and positivity of the singular part of $\dd x$ give
\[
 \int p^2-\int g^2
 \ge-\int_0^1 w(x'-y')\,\dd s
 \ge-\int_{(0,1)}w\,\dd(x-y)=\int_0^1w'(x-y)\,\dd s .
\]
The Stieltjes integral allows gaps in the support of $p$. Integrate first on compact subintervals with continuity endpoints. The boundary terms vanish since $w=O(\min(s,1-s))$ and monotonicity and $L^2$ give $|x|=O(\min(s,1-s)^{-1/2})$. The integral of $w\,\dd x$ is then finite by monotone convergence. From $g''=ag-b$ and symmetry one obtains $2g'(y(s))=a(2s-1)-2by(s)$. Since $D(p)=D(g)$, it follows that
\begin{equation}
 \int p^2-\int g^2\ge
 b\big(\|x-y\|_2^2+\|y\|_2^2-\|x\|_2^2\big).
 \label{eq:rootstability}
\end{equation}
Thus $g$ is the unique centered minimizer for variance at most $\|y\|_2^2$ if $b>0$. At $b=0$ use the distribution function $G$ of $p$. Cauchy--Schwarz gives
\[
 H(p)=2\pi\int p^2\int G(1-G)
 \ge2\pi\left(\int_0^1\sqrt{s(1-s)}\,\dd s\right)^2=\pi^3/32.
\]
Equality requires $G'=k\sqrt{G(1-G)}$ almost everywhere on $0<G<1$. Integration gives precisely the cosine law up to translation and scaling.

The normalized densities vary continuously in $L^2$ by elementary limits, including at zero and as $a\to\infty$. At the cosine endpoint $D=1/2$ and $\operatorname{Var}Z=1-8/\pi^2$. At the uniform endpoint $D=2/3$ and $\operatorname{Var}Z=1/3$. Two distinct finite parameters cannot yield the same ratio. Otherwise the two optimal densities would be dilates by uniqueness. Their centering and equal supports fix the dilation, and subtraction of the two differential equations would make the density constant. Continuity and injectivity prove the stated ordering. At $3/2$ equality in the quantile Cauchy--Schwarz inequality forces a uniform law. The equality case just proved gives strictness away from the cosine endpoint on this branch.

For $v>v_{\rm cos}$ use a centered cosine draw with $D=1$. Mix its law with a translate by $R$ of weight $t/R^2$. For bounded $t\ge0$, $D\to1$ and the variance increases by $t(1-t/R^2)$. The ratio varies continuously from $v_{\rm cos}$ to a value above $v$ if $t$ ranges from zero to a fixed number greater than $(v-v_{\rm cos})/2$ and $R$ is large. Choose $t$ to give the exact ratio and rescale to $D=1$. The objective tends to $\pi^3/32$ by $L^2$ convergence before rescaling. The sharp Cauchy--Schwarz bound above rules out attainment at this ratio.

Finally, for $3/2<v\le v_{\rm cos}$, equality with $V(v)$ would give a compactly supported spectral minimizer of the relaxed problem. The common-zero argument in Appendix~\ref{sec:dual} excludes this. For $v\ge v_{\rm cos}$ use monotonicity of $V$ and the strict gap at $v_{\rm cos}$. Continuity on the remaining compact interval gives the uniform assertion.
\end{proof}

For example, the parabolic member has $D=18/35$ and $r=245/162$. Hence $V(245/162)<54\pi/175$. The family characterizes the restricted problem only. Its strict gap shows that even allowing all probability densities as generators misses the full lower bound at every interior ratio.

\section{Bounds on Laue's variance product}\label{app:laue}
\subsection{Fourier invariance and the variance product}
\label{sec:laue-direct}
The estimate in Eq.~\textup{(\ref{eq:laue_lower})} uses the same sharp coefficient twice. To retain the relation between the two densities, we first balance their variances by reciprocal dilation and then use the symmetry of the resulting pair. The use of Fourier eigenspaces also occurs in sign uncertainty principles. Cohn and Gon\c{c}alves \cite{CohnGoncalves2019} relate those problems to the Cohn--Elkies linear programming bound. Here the objective is a second moment. The dual test below uses an eigenfunction with eigenvalue $-1$ to minorize a quadratic function against densities in the $+1$ eigenspace.

We always take the continuous representative of a Fourier-fixed $L^1$ function, namely its transform. This convention is necessary for statements about pointwise zeros. A finite second moment then gives a $C^2$ representative by differentiation under the integral.

\begin{theorem}[Laue's variance product]\label{thm:newlaue}
For $\mathcal Fu(y)=(2\pi)^{-1/2}\int_{\mathbb R}e^{-ixy}u(x)\,dx$, we have
\begin{equation}
 \sqrt{\Lambda}=\min_{\substack{u\ge0,\ \int_{\mathbb R}u=1\\
                              \mathcal Fu=u}}
                 \int_{\mathbb R}x^2u(x)\,dx,
 \qquad
 0.84422892102<\Lambda<0.84495025205 .
 \label{eq:laue-direct}
\end{equation}
No minimizer in this representation dominates a positive multiple of $e^{-x^2/2}$ on the whole real line.
\end{theorem}

For an even nonnegative function $u$ of finite positive mass and finite second moment, write $\mathcal V(u)=\int x^2u(x)\,dx/\int u(x)\,dx$.

\begin{proof}[Proof of Theorem~\ref{thm:newlaue}]
\emph{Reduction to Fourier-invariant densities.}
For an admissible pair with both variances finite, replace $q$ by $q_a(x)=a^{-1}q(x/a)$. The variances of the normalized pair are multiplied by $a^2$ and $a^{-2}$ respectively. Choose $a$ to equalize them. Then $u=q_a+\mathcal Fq_a$ is nonnegative and Fourier fixed by evenness. In fact $\mathcal Fq_a=\sqrt{2\pi}q_a(0)\widetilde q_a$ by the adjoint normalization. Since the two terms have equal normalized variance, so does their sum. Conversely normalizing a fixed function gives a self-adjoint density. This proves the infimum identity. Fixed probability densities along a minimizing sequence are tight by their bounded second moments. A weak subsequential limit is fixed as a tempered distribution by testing with Schwartz functions. The Fourier transform of a finite measure is bounded and continuous. Thus the limit has a continuous density, is nonnegative with mass one, and minimizes by lower semicontinuity. A minimizer dominating a positive Gaussian multiple would permit subtraction of a small such multiple. Renormalization then decreases its variance since the Gaussian has variance one and the upper trial below has smaller variance.

\emph{Hermite upper and lower bounds.}
For the physicists' Hermite polynomials put $y=x^2/2$ and define
\begin{equation}
 B_m(y)=\frac{m!}{(2m)!}H_{2m}(x)
 =\sum_{j=0}^m(-1)^{m-j}\binom mj\frac{8^j j!}{(2j)!}y^j .
\end{equation}
The Fourier transform of $e^{-x^2/2}e^{2tx-t^2}$ equals $e^{-x^2/2}e^{-2itx+t^2}$ in the transformed variable, so $e^{-y}B_m(y)$ has eigenvalue $(-1)^m$. With the coefficients of Appendix~\ref{sec:sharpgrid}, define
\begin{equation}
 Q(y)=\sum_{i=0}^{89}e_i B_{2i}(y),\qquad
 H(x)=e^{-y}\sum_{i=0}^{999}c_iB_{2i+1}(y),\qquad v_{\rm L}=0.9188188 .
 \label{eq:hermite-trials}
\end{equation}
The tests in Appendices~\ref{sec:upperlaue} and~\ref{sec:lowerlaue} certify $Q>0$ for $y\ge0$ and $x^2-H(x)>v_{\rm L}$ for every real $x$. For the Fourier-fixed trial $w=e^{-y}Q(y)$, differentiation at zero gives
\begin{equation}
 \mathcal V(w)=-w''(0)/w(0)
 =\frac{\sum_i(8i+1)e_i}{\sum_i e_i},\qquad
 \mathcal V(w)^2<0.84495025205.
 \label{eq:trial-variance}
\end{equation}
Write $u_{90}=w/\int w$. By Fourier symmetry and Fubini, $\int uH=\int u\,\mathcal F H=-\int uH=0$ for every fixed density $u$.

\emph{Integration of the residual.}
For a minimizer $u$ of mass one, the upper trial gives $\mathcal V(u)<V_0=0.919212$. Put $R=x^2-H-v_{\rm L}$. Appendix~\ref{sec:peel25} constructs a common subdensity $0\le h\le u$ and proves $\int Rh>0.000000508148$. Thus
\begin{equation}
 \sqrt{\Lambda}-v_{\rm L}=\int Ru\ge\int Rh>0.000000508148 .
 \label{eq:residual-bound}
\end{equation}
Squaring $0.918819308148$ gives a number larger than $0.84422892102$.
\end{proof}

\subsection{Rational inputs for the variance product}\label{sec:sharpgrid}
Use the polynomials and Fourier convention of Theorem~\ref{thm:newlaue}. For the upper bound, \texttt{upper.txt} lists $e_0,\ldots,e_{89}$. For the lower bound, the first entry in \texttt{lower.txt} is $v_{\rm L}$, followed by $c_0,\ldots,c_{999}$, of which 244 are nonzero. Indices increase from zero and all entries are rational.

\subsection{An admissible upper trial}\label{sec:upperlaue}
For $Q$ clear the positive denominators and map a finite interval to $[0,1]$. For its coefficients $a_j$ in the new variable, start with $s=0$ and update $s\gets a_j+\min(0,s)$ in descending order. Horner's rule shows that the final $s$ is a lower bound. If $s\le0$, bisect and repeat on each half, clearing positive powers of two. Use $[0,1]$ and then $[k,2k]$ with $k=1,2,4,\ldots$. The test accepts 207 terminal intervals. At $k=512$ all coefficients of $Q(k(1+t))$ are nonnegative with positive constant term, covering the remaining ray. Substitution in \eqref{eq:trial-variance} gives the claimed upper bound by integer comparison after squaring.

\subsection{A global lower test}\label{sec:lowerlaue}
The highest Hermite index is $n=3998$. Put $k=32$, $D=256$, $R=b=90$ and $M=4(n+k+1)\sum_i|c_i|$. We check $M<2^{30}$, $b^2\ge2(n+k+1)$ and $R^2\ge2n+2$. For a normalized Hermite function $h_j$ the oscillator equation gives $\|h'_j\|_2^2\le 2j+1$ and $\|h_j\|_\infty^2\le2\|h_j\|_2\|h'_j\|_2$. The multiple relating $e^{-y}B_m$ to $h_{2m}$ is $\pi^{1/4}2^m/\sqrt{\binom{2m}{m}}\le 2\sqrt{2m+1}$, by the largest term of the binomial sum. Differentiation of $h_j$ produces its two neighbors with absolute coefficients $\sqrt{j/2},\sqrt{(j+1)/2}$. Their sum is at most $\sqrt{2(j+1)}$. After $k$ differentiations the sum of the absolute coefficients starting from one normalized mode is at most $[2(n+k+1)]^{k/2}\le b^k$. The remaining factor per original mode is bounded by $2\sqrt{n+1}\,\sqrt2[2(n+k)+1]^{1/4}\le4(n+k+1)$. Hence $\|H^{(k)}\|_\infty\le M b^k$ and the sum of the separate supremum bounds for the undifferentiated terms is at most $M$. On $[R,\infty)$ each $h_j$, $j\le n$, has $h_j''=(x^2-2j-1)h_j$. Comparing both signs to $\|h_j\|_\infty e^{R-x}$ by the maximum principle gives $|H(x)|\le M e^{R-x}$. In detail, any positive interior maximum of either signed difference would have strictly positive second derivative, while its endpoint values are nonpositive in the limit. For $x\ge120$ the bound is below one. Evenness covers the other tail.

On the cell $x=(l+t)/D$, $0\le t\le1$, interpolate $F(x)=x^2-H(x)$ at $x=(l+r)/D$ for $r=-15,\ldots,16$. Pairing the distances $t+j$ and $1-t+j$ for $0\le j<16$ bounds their product over all nodes by $(16!)^2$. The interpolation remainder is therefore at most $M(b/D)^k/\binom{k}{k/2}$. Node values are replaced by upper dyadic bounds on $F$ with error at most $2/T$, $T=2^{96}$. For each Lagrange basis polynomial the numerator in absolute value is bounded by $(16!)^2$, even after omitting one factor, since each of the integer factor bounds is at least one. Its denominator at node index $j=0,\ldots,31$ is $j!(31-j)!$. A conservative bound on the sum of absolute values is $k2^{k-1}$, since the sum of the reciprocal denominators is $2^{k-1}/(k-1)!$ and $((k/2)!)^2\le k!$. The resulting polynomial $I_l(t)$ thus satisfies
\begin{equation}
 |F((l+t)/D)-I_l(t)|\le
 \delta= M(b/D)^k/\binom{k}{k/2}+2k2^{k-1}/T
 <6.3\times10^{-17}.
 \label{eq:interpolation-error}
\end{equation}

\paragraph{Node evaluation and positivity.}
At $x=l/D$ define $U_m=D^{2m}(2m-1)!!B_m(x^2/2)$. Then $U_{-1}=0$ by convention, $U_0=1$, and the Hermite recurrence gives
\begin{equation}
 U_{m+1}=[2l^2-(4m+1)D^2]U_m-2m(2m-1)D^4 U_{m-1}.
 \label{eq:node-recurrence}
\end{equation}
Evaluate the sum with a common coefficient denominator, increasing the polynomial denominator by $D^2(2m+1)$ at each step. To enclose $e^y$ let $z=y/2^{128}$. It is exactly representable on the $2^{-320}$ grid. Start with $1+z\le e^z\le1+z+z^2$ for $0\le z\le1$, from the exponential series, then square $128$ times rounding outwards on this grid. Division with the sign of the numerator taken into account encloses $TH$ between integers at most two units apart, checked at every node. Negative indices use evenness.

With $U=1-t,V=t$ the Lagrange numerator at node $r$ becomes $\prod_{s\ne r}[-sU+(1-s)V]$. Clearing denominators yields the homogeneous coefficients of $31!\{T I_l(t)-\lfloor T(v_{\rm L}+\delta)\rfloor-1\}$, where the constant is homogenized by $(U+V)^{31}$. Strictly positive coefficients prove the claim on the cell. Otherwise we substitute $t/2$ and $(1+t)/2$ and repeat after clearing positive powers of two. All 30720 cells pass, with 30870 terminal intervals. Thus $F>v_{\rm L}$, including between nodes. The calculation uses outward rounding for the nodal intervals and exact integer arithmetic for the homogeneous polynomials.

The largest index used in the node calculation is 30736. The integer multipliers fit in a signed 64-bit word and accumulated values use arbitrary precision. A second check uses 34 nodes, backward recurrence and interval evaluation of the power basis.

\subsection{A common subdensity and the residual integral}\label{sec:peel25}
Let $u$ be a Fourier-fixed probability density with second moment at most $V=0.919212$. Write $f=\sqrt{2\pi}\,u$. Start with $h_0=0$. For any even $0\le h_j\le u$ write $m=1-\int h_j$ and $w=V-\int y^2 h_j(y)\,dy$. When $m>0$ the normalized remainder has second moment at most $w/m$.

Applying the nonincreasing convex minorant $D_0$ from the proof of Proposition~\ref{prop:cosine_envelope} to $(u-h_j)/m$ gives
\begin{equation}
 f(x)\ge\int h_j(y)\cos(xy)\,dy+
 m\cos\!\left(\min\{|x|\sqrt{w/m},\pi\}\right).
 \label{eq:common-minorant}
\end{equation}

Put $c=0.79788<\sqrt{2/\pi}$, $T(z)=\sum_{i=0}^{19}(-1)^iz^{2i}/(2i)!$ and $A(x)=\int h_j(y)T(xy)\,dy$. The lower Taylor bound $T(z)\le\cos z$ on the whole line follows by integrating the preceding even-order bounds twice, beginning with $\cos z\le1$. For each pair $(a,b)$ below take $P=A+mT(x\sqrt{w/m})$ on $[0,a]$ and $P=A-m$ on $(a,b]$. Round each coefficient of each polynomial in $x^2$ down to a multiple of $10^{-25}$. Use $h_{j+1}(x)=cP(|x|)/2$ on the indicated intervals and zero elsewhere. At an endpoint either valid lower value suffices.
\[
\begin{array}{c|rrrrrrrr}
j+1&1&2&3&4&5&6&7&8\\\hline
a&1.63&1.82&1.57&1.47&1.43&1.41&1.40&1.39\\
b&1.63&2.21&2.33&2.40&2.44&2.46&2.47&2.48
\end{array}
\] Use these eight pairs first. Repeat $(a,b)=(1.38,2.49)$ sixteen times and finish with $(1.38,2.495)$. The inner cutoff keeps $x\sqrt{w/m}<\pi$, while the outer piece uses $\cos z\ge-1$. At each step we verify $m,w>0$, $a^2 w<(3.14159)^2m$ and positivity of every Bernstein coefficient in $x^2$ on each nonempty piece. Thus $0\le h_{j+1}\le u$ by induction.

Exact monomial integration of $h=h_{25}$ gives
\[
 \int h>0.98106485,\qquad
 \int x^2h(x)\,\dd x>0.82300104 .
\]
These lower bounds are also the inputs to Proposition~\ref{prop:pointwise}.

For the residual $R(x)=x^2-v_{\rm L}-H(x)$ put $H=e^{-x^2/2}\sum_k a_k x^{2k}$. The term with $m=2i+1$ contributes $-c_i(-4)^k m!/[(m-k)!(2k)!]$ to $a_k$ for $k\le m$. Truncate the polynomial at $N=480$ and the exponential at degree $J_0=184$ in $x^2$. With $Y=2.495^2$, $M_0=1999$ and $W=\sum_i|c_i|$, the resulting residual $\widetilde R$ has uniform error on the support of $h$ bounded by
\[
 E=2W\frac{(4M_0Y)^{N+1}}{(2N+2)!}+
 \left(\sum_{k=0}^{N}|a_k|Y^k\right)
 \frac{(Y/2)^{J_0+1}}{(J_0+1)!}<10^{-45}.
\]
The ratio of successive majorants in the first omitted tail is less than $1/2$. The second term uses Taylor's remainder on the negative real axis. Integrating on the two pieces with $\int_0^z x^{2i}\dd x=z^{2i+1}/(2i+1)$ and using $\int h\le1$ gives
\begin{equation}
 \int Ru\ \ge\ \int Rh\ \ge\ \int\widetilde R h-E
 >0.0000005081485.
 \label{eq:residual-integral}
\end{equation}
The first inequality in \eqref{eq:residual-integral} uses the sign of $R$ on the entire line. The iteration only uses the Fourier identity for $u$ and places no Fourier constraint on $u-h$.

\section{Minimizers of the variance product and adjoint pairs}
\label{app:structure}
\subsection{Perturbing the Gaussian}
An elementary perturbation already lowers the Gaussian variance. Let $\phi(x)=e^{-x^2/2}/\sqrt{2\pi}$, $y=x^2/2$ and $P=B_4-3B_2$. Since $P(0)=-2$ and $P$ is bounded below on the positive half-line, the Fourier-fixed function $u_\epsilon=\phi[1+\epsilon P(y)]/(1-2\epsilon)$ is nonnegative for all sufficiently small $\epsilon>0$. Fourier invariance gives $\int u_\epsilon=\sqrt{2\pi}u_\epsilon(0)=1$, and the curvature formula gives $\mathcal V(u_\epsilon)=(1-10\epsilon)/(1-2\epsilon)<1$. Can a higher finite expansion attain the minimum?

\begin{corollary}[Exclusion of finite Hermite expansions]
\label{cor:no-finite-hermite}
No minimizer on the Fourier fixed cone is a polynomial times $e^{-x^2/2}$. In particular, every nonzero nonnegative Fourier-fixed finite Hermite trial, including one with real zeros, has a strictly improving feasible perturbation.
\end{corollary}
\begin{proof}
Theorem~\ref{thm:zerogap} below forces infinitely many zeros, whereas a nonzero polynomial has only finitely many. For any normalized finite trial the density theorem (Theorem~\ref{thm:positive-density}) therefore supplies a finite trial of smaller variance. Mixing an arbitrarily small fraction of the latter into the former gives the perturbation. A further sufficiently small admixture of the standard Gaussian makes it strictly positive and preserves strict improvement.
\end{proof}

\subsection{Common zeros and positive Hermite approximation}
The location of zeros has a different variational origin in sign uncertainty problems. Gon\c{c}alves, Oliveira e Silva and Steinerberger \cite[Theorem~4]{GoncalvesOliveiraSteinerberger2017} prove that each radial extremizer has infinitely many zeros beyond its last sign change. Their term \emph{double root} means a zero without a local sign change. In dimension twelve Cohn and Gon\c{c}alves \cite[Lemma~2.2]{CohnGoncalves2019} force simultaneous zeros of the function and its transform at radii $\sqrt{2j}$, $j=0,1,\ldots$, when both last sign-change radii are at most $\sqrt2$ in their Fourier convention.

Here the objective is the variance on the line and $u$ is globally nonnegative with $u(0)=1/\sqrt{2\pi}$. The local perturbation below places a common zero of all normalized minimizing densities in a shrinking interval about each sufficiently distant point. It gives neither a prescribed sequence of exact radii nor an exact order of vanishing.

\begin{theorem}[Zeros at large distances]\label{thm:zerogap}
Let $v_*=\sqrt{\Lambda}$. For every $R>4$ there is a point $z_R\in[R-4R^{-2/3},R+4R^{-2/3}]$ at which every nonnegative Fourier-fixed probability density of variance $v_*$ vanishes.
\end{theorem}
\begin{proof}
Use $b(x)=\sqrt2\cos(\pi x)\mathbf1_{|x|\le1/2}$ and $h=b*b$. The zero extension of $b$ lies in $H^1(\R)$ since its boundary values vanish. As $b$ is even, $h$ is its autocorrelation, with $h''(x)=-\int b'(y)b'(y+x)\dd y$ continuous by $L^2$ translation. Then $h\ge0$ is supported in $[-1,1]$, $\mathcal Fh\ge0$, $h(0)=1$, $-h''(0)=\|b'\|_2^2=\pi^2$, and $\int h=8/\pi^2$. The Fourier transform of $b$ is $O(|x|^{-2})$ by two integrations by parts on the support (the second includes endpoint terms). Thus $\mathcal Fh=\sqrt{2\pi}(\mathcal Fb)^2$ has a finite second moment. For $w=4R^{-2/3}$ put $H(x)=h(x/w)$ and
\[
 p(x)=H(x)-\tfrac12 H(x-R)-\tfrac12 H(x+R),\qquad
 g=p+\mathcal Fp .
\]
Since $\mathcal Fp=(1-\cos(Rx))\mathcal FH\ge0$, the Fourier-fixed function $g$ can be negative only inside the two translated intervals. At the origin $g(0)=1$ and
\[
 -g''(0)-v_*g(0)
 =\pi^2/w^2-v_*-8R^2w/(\pi^2\sqrt{2\pi})<0 .
\]
Indeed $R>2w$ separates the three supports, $\int p=0$ and $(\mathcal Fp)''(0)=R^2\mathcal FH(0)$. Also $g$ is integrable with finite absolute second moment by the decay just proved, so differentiation of its Fourier identity is legitimate. The two competing terms are proportional to $w^{-2}$ and $R^2w$. The choice $R^2w^3=64>\pi^4\sqrt{2\pi}/8$ gives the strict sign. We make no optimality claim for the constant or the exponent in this localization estimate. If a minimizer were positive on the stated compact interval, evenness and continuity would allow a small positive multiple of $g$ to be added. For $u$ of mass one and $\epsilon>0$ small, the new mass is $1+\epsilon\sqrt{2\pi}g(0)>0$ and
\[
 \mathcal V(u+\epsilon g)-v_*=
 \frac{\epsilon\sqrt{2\pi}[-g''(0)-v_*g(0)]}
      {1+\epsilon\sqrt{2\pi}g(0)}<0,
\]
a contradiction. The average of any finite family is also a minimizer. By nonnegativity a zero of that average is a common zero of the family. The closed zero sets in the stated compact interval therefore have the finite intersection property, proving the last claim.
\end{proof}

At each common zero $u'(z_R)=0$ by differentiability and nonnegativity. For an optimal adjoint pair, first scale the two variances to equality as in Theorem~\ref{thm:newlaue}. The normalized sum of $q_a$ and $\mathcal Fq_a$ is then a minimizer. Since both summands are nonnegative, the same $z_R$ is a zero of both balanced densities. The scaling matters, as an arbitrary dilation would also move their zeros.

The zeros in Theorem~\ref{thm:zerogap} exclude any polynomial times a Gaussian. Nevertheless the same finite-dimensional spaces approximate the minimum. The sign constraint is essential here since truncating a Hermite expansion need not preserve nonnegativity.

For the last sign-change problem, Gon\c{c}alves, Oliveira e Silva and Ramos \cite{GoncalvesOliveiraRamos2021} proved a Schwartz approximation result on the line. Xu \cite[Theorem~1]{Xu2026Sign} shows that the sharp constants for either sign in every dimension are unchanged by imposing both the Schwartz and band-limitation conditions. For either sign $s$ and every $R>A_s(d)$, Corollary~2 gives a radial Schwartz function $g$ with $\widehat g=sg$, $g(0)=0$ and $g(x)>0$ for $|x|\ge R$.

For a radial Fourier eigenfunction in the sign uncertainty class, Xu \cite[Proposition~5]{Xu2026Sign} approximates both the function and its Fourier transform in $L^1$, with the prescribed signs outside a slightly enlarged radius. The approximant has a smooth, compactly supported Fourier transform. The intermediate eigenfunction $u$ in \cite[Lemma~6]{Xu2026Sign} satisfies $u(x)\ge c(1+|x|)^{-d-1}$ for all sufficiently large $|x|$, where $c>0$. Its second absolute moment diverges, since the radial integrand is bounded below by a positive constant for large radii. This observation concerns the intermediate perturbation alone.

In our problem nonnegativity must hold everywhere and the second moment must converge. To obtain finite Hermite approximants with both properties, we separate the positive cones, represent the separating functional on polynomial tests by a positive measure and pass to the full cone using the Mehler kernel (Appendix~\ref{app:positive-density}).

\begin{theorem}[Approximation in the positive cone]\label{thm:positive-density}
Let $X_2=L^1(\mathbb R,(1+x^2)\,dx)$ and let $\mathcal C$ be its cone of nonnegative Fourier-fixed functions. Write $h_j$ for the normalized Hermite functions and put $\mathcal C_n=\mathcal C\cap\mathrm{span}\{h_0,h_4,\ldots,h_{4n}\}$. Then $\bigcup_n\mathcal C_n$ is dense in $\mathcal C$ in $X_2$. The minima $b_n$ of the second moment over unit-mass elements of $\mathcal C_n$ satisfy
\begin{equation}
 b_n>\sqrt{\Lambda}\quad(n<\infty),\qquad b_n\downarrow\sqrt{\Lambda}.
 \label{eq:hermite-limit}
\end{equation}
\end{theorem}
\begin{proof}
The density assertion is proved in Appendix~\ref{app:positive-density}. At each order the unit-mass slice is closed and bounded in the finite-dimensional $L^1$ norm and contains the standard Gaussian. It is compact, so the minimum exists. Theorem~\ref{thm:zerogap} gives strictness. Approximate a minimizing density in $X_2$ and divide each approximant by its mass, which tends to one. The second moments then converge, and nesting gives the monotone limit.
\end{proof}

\subsection{Pointwise approximation of Fourier-invariant minimizers}
The same common subdensity that improves the variance bound also controls the shape of every minimizer.

\begin{proposition}[Pointwise approximation]\label{prop:pointwise}
For any two nonnegative Fourier-fixed probability densities $u_1,u_2$ of variance at most $V_0=0.919212$,
\[
 |u_1(x)-u_2(x)|\le
 \frac{\min\{0.03787030,\,0.09621096\,x^2/2\}}{\sqrt{2\pi}} .
\]
In particular one may take any minimizer and the normalized trial $u_{90}$ (polynomial degree 178 in $y=x^2/2$) of Theorem~\ref{thm:newlaue}.
\end{proposition}
\begin{proof}
By Appendix~\ref{sec:peel25}, $r_i=u_i-h\ge0$ have equal mass below $0.01893515$ and second moments below $0.09621096$. Fourier invariance and cancellation of the common mass give
\[
 \sqrt{2\pi}(u_1-u_2)(x)
 =\int (1-\cos(xy))(r_2-r_1)(y)\,\dd y .
\]
Since $0\le1-\cos z\le\min\{2,z^2/2\}$, each remainder integrates against this kernel to a number between zero and the numerator in the bound. Their difference has the asserted absolute bound.
\end{proof}

\begin{figure}[!htbp]
\centering
\includegraphics[width=.99\linewidth]{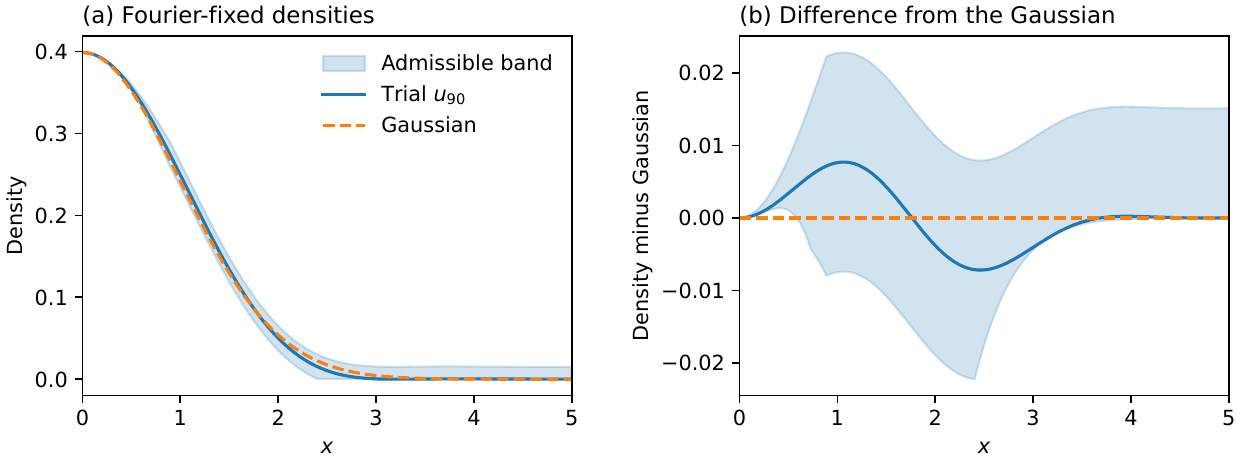}
\caption{\small \textbf{Hermite approximation and bounds on the minimizing density.} (a) The normalized Hermite trial $u_{90}$ and the standard Gaussian $\phi$. (b) Subtracting $\phi$ resolves the change in shape. The shaded region encloses every mass-one Fourier-fixed minimizer. It follows from the estimate in Proposition~\ref{prop:pointwise}, nonnegativity and the bounds from the second moment. The band is deterministic and carries no sampling interpretation. The finite trial itself cannot minimize the variance (Corollary~\ref{cor:no-finite-hermite}).}
\label{fig:laueprofile}
\end{figure}

The uniform error is below $0.015109$. Near zero the quadratic estimate is stronger. Figure~\ref{fig:laueprofile} resolves the change in curvature by subtracting the Gaussian of the same height. For the band in that figure, intersect $u_{90}(x)\pm E(x)$, where $E$ is the displayed error, with $[0,\infty)$ and $[(1-V_0x^2/2)/\sqrt{2\pi},1/\sqrt{2\pi}]$. The last interval follows by integrating $1-z^2/2\le\cos z\le1$ against the density with $z=xy$.

\subsection{The cost of optimizing one member of an adjoint pair}
How close can both adjoints come to the single-moment optimum $C_2$? In the notation of Corollary~\ref{cor:adjoint_uncertainty}, assume both variances are finite and write
\[
 Y=\pi q(0)M_2(q),\qquad
 Y^\vee=\pi\widetilde q(0)M_2(\widetilde q).
\]
Each is the product $J\Omega_2$ of Section~\ref{sec:joint}, evaluated on the corresponding characteristic function. Both are invariant under reciprocal dilations.

\begin{proposition}[Adjoint minimax identity]\label{prop:adjointprice}
Writing $K=(\pi/2)\sqrt\Lambda$, one has
\begin{equation}
 \min_q\max\{Y,Y^\vee\}=\sqrt K
 =\sqrt{\pi/2}\,\Lambda^{1/4},\qquad
 1.2013647<\sqrt K<1.2016216 .
\end{equation}
Equality holds precisely when the variance product is minimal and the two correlation products agree. For $Y\le a<\sqrt K$,
\begin{equation}
 Y^\vee\ge K/a,\qquad
 \frac{Y^\vee-Y}{Y^\vee+Y}\ge\frac{K-a^2}{K+a^2}.
\end{equation}
In particular, $Y\le1.192147776$ forces $Y^\vee>1.2106529$, so the adjoint product exceeds $Y$ by more than $1.5522\%$.
\end{proposition}
\begin{proof}
Since $\widetilde q(0)=1/(2\pi q(0))$, $YY^\vee=(\pi/2)M_2(q)M_2(\widetilde q)\ge K$. The maximum dominates the geometric mean. Equality in both steps holds for a Fourier-fixed minimizer of Theorem~\ref{thm:newlaue}. For $Y\le a$ we have $Y^\vee/Y\ge K/a^2$. Applying the increasing map $r\mapsto(r-1)/(r+1)$ proves the difference estimate. For the decimal comparisons, substitute the bounds of Theorem~\ref{thm:newlaue} and $3.14159265358979<\pi<3.14159265358980$ and square positive quantities. At $a=1.192147776$ these give $K>1.2106529\,a$ and $K>1.015522\,a^2$.
\end{proof}
Thus an almost minimal one-sided correlation product has an unavoidable cost on its Fourier adjoint. The latter is an auxiliary correlation. Interpreting it as the stress response of another fluid would require an independent realization result.

\section{Density of the positive finite Hermite cones}
\label{app:positive-density}
We prove the density assertion of Theorem~\ref{thm:positive-density} with the unitary Fourier transform of Theorem~\ref{thm:newlaue}. Put $G(x)=e^{-x^2/2}$ and write $H_j$ for the physicists' Hermite polynomials, so $h_j$ is a positive multiple of $GH_j$.

\subsection{From separation to a positive measure}
Work in the real even subspace of $X_2$. The cone of nonnegative Fourier-fixed elements is closed since $X_2$ convergence implies distributional convergence. By separation of a closed convex cone it suffices to consider any real even $z$ with $|z(x)|\le C(1+x^2)$ almost everywhere and $\int zu\ge0$ for all $u\in\bigcup_n\mathcal C_n$, and to prove the same inequality for every $u\in\mathcal C$. On $\mathcal P_4=\mathrm{span}\{H_{4j}:j\ge0\}$ define $\ell(p)=\int zGp$. It is positive on pointwise nonnegative members of this space. Every real polynomial $q$ is bounded above and below by elements of $\mathcal P_4$ since a higher even-degree $H_{4j}$ with sufficiently large added constant dominates $|q|$. Thus $p(q)=\inf\{\ell(a):a\in\mathcal P_4,\ a\ge q\}$ is a finite sublinear functional extending $\ell$. A Hahn--Banach extension dominated by it is positive, by testing $-q$ when $q\ge0$. By the Hamburger moment theorem \cite{Schmudgen2017} it has a positive representing measure $\rho$, which we may symmetrize without affecting $\mathcal P_4$. Put $d\lambda=G^{-1}d\rho$. For now this is only a locally finite measure.

\subsection{A Gaussian integrability interval}
For $m=4j\ge4$ put $p_m=2^{-m}H_m$. All roots lie in $[-2\sqrt m,2\sqrt m]$. Indeed the Jacobi matrix has off-diagonal entries $\sqrt{k/2}$ for $1\le k<m$, and its maximum absolute row sum gives the bound \cite{DLMFJacobi}. Consequently $p_m(x)\ge(|x|/2)^m$ for $|x|\ge4\sqrt m$, while on the remaining interval $|p_m|\le(6\sqrt m)^m$. In addition
\[
 \left|\int p_m\,d\rho\right|
 =\left|\int z Gp_m\,dx\right|\le (K_1\sqrt m)^m ,
\]
using $|p_m(x)|\le(|x|+2\sqrt m)^m$ and the Gaussian moments. Splitting the integral into the two regions gives $\int |x|^m\,d\rho\le (K_2\sqrt m)^m$. Cauchy--Schwarz gives the intermediate even moments. Thus $\int e^{\epsilon x^2}d\rho<\infty$ for some $\epsilon>0$, by the exponential series and the factorial bound $n!\ge(n/e)^n$.

\subsection{Reciprocal widths force polynomial growth}
Write $G_t=e^{-tx^2/2}$ and $L(t)=\int G_t\,d\lambda$, $Z(t)=\int G_t z\,dx$. The former is analytic for real $t$ near one, the latter for all $t>0$. We claim
\[
 L(t)+t^{-1/2}L(1/t)=Z(t)+t^{-1/2}Z(1/t),\quad t>0.
\]
Indeed every derivative at $t=1$ of $G_t+t^{-1/2}G_{1/t}=G_t+\mathcal F G_t$ is Fourier fixed and equals $G$ times a polynomial in $\mathcal P_4$. Its pairings agree by construction. Differentiation and the convergent Taylor series are justified by the exponential moment just proved.

For completeness let $\tau$ be the infimum of the positive $t$ for which $L(t)<\infty$. If $\tau>0$, then $\tau<1$ and the identity holds on $(\tau,1/\tau)$ by analyticity. Solving it for $L(t)$ gives an analytic continuation to a neighborhood of $\tau$, since $1/\tau>\tau$. As $t\downarrow\tau$, monotone convergence identifies the finite alternating derivatives at $\tau$ with $\int(x^2/2)^j G_\tau\,d\lambda$. For small $h>0$ the Taylor series at $\tau$ evaluated at $\tau-h$ has nonnegative terms. Summing inside the integral gives $L(\tau-h)<\infty$, a contradiction. This proves the claim. For $0<t\le1$, nonnegativity now gives $L(t)\le |Z(t)|+t^{-1/2}|Z(1/t)|=O(t^{-3/2})$. Taking $t=R^{-2}$ yields $\lambda([-R,R])=O(R^3)$ for $R\ge1$.

\subsection{Passage from Gaussian tests to the full cone}
The growth bound makes $\lambda$ tempered. Thus $\lambda-z\,dx$ annihilates every Fourier-fixed Schwartz function. Indeed, for a Schwartz function the Hermite coefficients decay faster than any power, by applying powers of the oscillator $-\partial_x^2+x^2$ and using its eigenvalues $2j+1$. The raising and lowering identities bound every Schwartz seminorm of $h_j$ by a power of $1+j$ (use the one-dimensional Sobolev inequality after applying the required powers of $x$ and derivatives). Hence the expansion converges in Schwartz space. Fourier invariance leaves only indices divisible by four.

For $0<r<1$, the Mehler operator $T_rh_j=r^jh_j$ has kernel \cite{DLMFMehler}
\begin{equation}
 K_r(x,y)=\frac{1}{\sqrt{\pi(1-r^2)}}
 \exp\left[-\frac{(1+r^2)(x^2+y^2)-4rxy}{2(1-r^2)}\right].
 \label{eq:mehler-kernel}
\end{equation}
This positive Schwartz kernel commutes with the Fourier transform. Every $u\in\mathcal C$ is bounded by Fourier inversion and belongs to $L^2$. Thus $T_ru$ is a nonnegative Fourier-fixed Schwartz function. To pass to $X_2$, set $a=(1-r^2)/(1+r^2)$ and $b=2r/(1+r^2)$. Completing the square in $x$ gives a normal density of mean $by$ and variance $a$, multiplied by $\sqrt{2/(1+r^2)}\exp(-ay^2/2)$. Consequently
\[
 \int(1+x^2)K_r(x,y)\,dx\le 3(1+y^2).
\]
As $r\uparrow1$, the multiplier tends uniformly to one on compact sets, $b\to1$ and $a\to0$. On compactly supported continuous inputs, dilation and multiplication thus converge in $X_2$, and Gaussian convolution converges by continuity of translations and Gaussian tail control. Explicitly, for $v\in X_2$ the translated function $\tau_h v(x)=v(x-h)$ has norm at most $2(1+h^2)\|v\|_{X_2}$. For a standard normal $Z$ the convolution error is bounded by $\mathbb E\|\tau_{\sqrt a Z}v-v\|_{X_2}$, which tends to zero by dominated convergence. This bound also controls convolution of the difference between the dilated input and its limit. Density and the uniform operator bound give $T_ru\to u$ in $X_2$. Since $|z|\le C(1+x^2)$,
\[
 \int zu=\lim_{r\uparrow1}\int zT_ru
        =\lim_{r\uparrow1}\int T_ru\,d\lambda\ge0 .
\]
This completes the separation argument.

\pdfbookmark[0]{References}{combinedbib}
\small
\setstretch{1.00}
\setlength{\bibsep}{2pt plus 1pt minus 0.5pt}
\bibliographystyle{unsrtnat}
\bibliography{references}
\end{document}